\documentclass[11pt]{amsart}

\usepackage[T1]{fontenc}
\usepackage[margin=1.1in]{geometry}
\usepackage{amsmath,amssymb,amsthm}
\usepackage{bm}
\usepackage{tabularx}
\usepackage{enumitem}
\usepackage{xcolor}
\usepackage[hidelinks,pdfusetitle]{hyperref}
\numberwithin{equation}{section}

\newtheorem{theorem}{Theorem}[section]
\newtheorem{proposition}[theorem]{Proposition}

\newtheorem{corollary}[theorem]{Corollary}

\theoremstyle{definition}
\newtheorem{definition}[theorem]{Definition}

\newcommand{\Z}{\mathbb Z}
\newcommand{\Sc}{\mathfrak S}
\newcommand{\C}{\mathcal C}
\newcommand{\A}{\mathcal A}
\newcommand{\D}{\mathcal D}

\newcommand{\LM}{\operatorname{LM}}
\newcommand{\LC}{\operatorname{LC}}

\newcommand{\Root}{\operatorname{Root}}

\newcommand{\gbvec}{\mathbf g}
\newcommand{\Avec}{\mathbf A}

\newcommand{\p}[1]{\bm{#1}}

\newcommand{\ind}{\mathbf1}
\newcommand{\ini}{\operatorname{in}}

\title[Algebraic Positive Certificates]{Algebraic Positive Certificates of Schubert Structure Constants for Schubert times Two-Row Schur Polynomials}
\author{Chenqi Mou}
\address{LMIB--School of Mathematical Sciences, Beihang University, Beijing 100191, China}
\address{International Research Center for Mathematics and Interdisciplinary Sciences, Hangzhou International Innovation Institute, Beihang University, Hangzhou 311115, China}
\email{chenqi.mou@buaa.edu.cn}
\thanks{This work was partially supported by the National Natural Science Foundation of China (NSFC 12471477).}
\date{}
\hypersetup{pdftitle={Algebraic Positive Certificates of Schubert Structure Constants for Schubert times Two-Row Schur Polynomials},pdfauthor={Chenqi Mou}}

\begin{document}
\begin{abstract}
   Manifest positivity of Schubert structure constants is a problem of wide interest in Schubert calculus. In this paper we study the special case for the multiplication of an arbitrary Schubert polynomial and a two-row Schur one and introduce the algebraic positive certificate of such a product, which rewrites the product as a positive sum of Schubert polynomials and a polynomial combination with respect to the Gr\"obner basis. We show that the positive certificate, which proves manifestly the positivity of the constants, can always be constructed in this case. The construction is based on a positive formula called the parent identity derived from Monk's rule to reduce the construction to that for its child products. In the same algebraic framework, we also propose the notion of mixed reduction of a polynomial by Schubert polynomials and a Gr\"obner basis to interpret the Schubert structure constants as the leading coefficients for reduction with Schubert polynomials. 
\end{abstract}
\maketitle

\section{Introduction}

The complete flag variety $\mathrm{Fl}(\mathbb C^n)$ parametrizes chains of nested subspaces \(0=V_0\subset V_1\subset\cdots\subset V_n=\mathbb C^n\) with \(\dim V_i=i\), and the Schubert classes form an integer basis of its cohomology ring $H^*(\mathrm{Fl}(\mathbb C^n))$. Borel's isomorphism identifies $H^*(\mathrm{Fl}(\mathbb C^n))$ with a quotient of a polynomial ring, where Schubert polynomials $\Sc_w$ with $w\in S_n$ provide distinguished polynomial representatives of the Schubert classes~\cite{LascouxSchutzenberger1982}. The coefficients $c_{uv}^w$ in the expansion $\overline{\Sc_u}\,\overline{\Sc_v} = \sum_{w\in S_n} c_{uv}^w\overline{\Sc_w}$ in the coinvariant quotient are called the \emph{Schubert structure constants}. They are non-negative intersection numbers by Kleiman's transversality theorem~\cite{Kleiman1974}, and Watanabe's Kra\'{s}kiewicz--Pragacz tensor filtrations also explain their positivity~\cite{Watanabe2015}. 

It is a problem of wide interest to give combinatorial formulas for proving manifest positivity of the Schubert structure constants~\cite{Knutson2022}. For Grassmannians, the structure constants are the Littlewood--Richardson coefficients, which can be characterized by the famous Littlewood--Richardson rule based on Young tableaux~\cite{Fulton1997}. There are many other special cases for which the combinatorial formulas are known by restricting the permutations or polynomial factors being multiplied. Here the puzzle model has been used to provide combinatorial interpretations for the cases of Grassmannians \cite{KnutsonTao2003}, two- and three-step flag varieties ~\cite{BKPT2016,KnutsonZinnJustinI2026}, and Schubert products for permutations with separated descents ~\cite{KnutsonZinnJustinIII2026}. Using bumpless pipe dreams and tableaux, Huang also gives a combinatorial multiplication rule for permutations with separated descents~\cite{Huang2023}. Alongside these combinatorial rules, Knutson develops a recursive method for computing individual Schubert structure constants based on descent-cycling and the Weyl group action~\cite{Knutson2001,Knutson2003}.

Schubert--Schur multiplication restricts the right factor to be a Schur polynomial while keeping the left Schubert polynomial arbitrary. Monk’s rule treats the one-box Schur factor~\cite{Monk1959}, while Sottile’s Pieri rules extend this to one-row and one-column shapes as well as hooks~\cite{Sottile1996}. Bergeron--Sottile's skew Schubert functions encode these coefficients as Schur coordinates of labeled $k$-Bruhat-chain generating functions~\cite{BergeronSottile2002}. Kohnert and Assaf give transition and truncation rules for general Schur shapes under suitable restrictions on the variables~\cite{Kohnert1997,Assaf2017}. M\'esz\'aros--Panova--Postnikov obtain nonnegative Fomin--Kirillov evaluations for hooks and certain other shapes, including two-row shapes with two boxes in the second row~\cite{MPP2014}.

In this paper we further restrict ourselves to Schur polynomials defined by two-row Young diagrams. In this case, Tao and Zheng give coefficient bounds under explicit support hypotheses~\cite{TaoZheng2024}. Yu establishes a vanishing criterion based on the length of a \(k\)-Bruhat interval and expresses the remaining structure constants in terms of Kostka numbers~\cite{Yu2026}. We construct their positive certificates as polynomial equations using the signed formula from Monk's rule and the Gr\"obner basis.

Consider the polynomial ring $P_n=\Z[x_1,\ldots,x_n]$ and let $I_n$ be the ideal in $P_n$ generated by the elementary symmetric polynomials. Then the quotient ring $A_n =P_n/I_n$ is isomorphic to $H^*(\mathrm{Fl}(\mathbb C^n))$ by Borel's isomorphism. A set $\{g_1^{(n)},\ldots,g_n^{(n)}\}$ of complete homogeneous polynomials forms a Gr\"obner basis of $I_n$. Let $s_{(m,r)}(\p{x}_a)$ be the Schur polynomial for a two-row Young diagram of shape $(m,r)$, with $m\ge r\ge2$, $a\ge3$, $n\ge a+m$, and $\pi\in S_n$. Then by an algebraic positive certificate of $\Sc_{\pi}s_{(m,r)}(\p{x}_a)$ we mean the following polynomial equality in $P_n$:
\begin{equation*} %
 \Sc_{\pi}s_{(m,r)}(\p{x}_a)=\sum_{w\in\mathcal W}c_w\Sc_w
                  +\sum_{i=1}^n A_i g_i^{(n)},
\end{equation*}
where $\mathcal W\subseteq S_n$, $c_w\in\Z_{>0}$, and $A_i\in P_n$. The set $\mathcal W$ may be empty, and the polynomial $A_i$ may have either sign. Projecting the positive certificate above into the quotient ring $A_n$ will immediately prove manifest positivity of the corresponding constants, and $c_w$ is equal to the specific Schubert structure constant of $\Sc_{\pi}s_{(m,r)}(\p{x}_a)$ w.r.t. the Schubert polynomial $\Sc_w$. %

We prove that in this case the positive certificates can always be constructed in finite steps, and the proofs we give are inductive and purely algebraic. It is known that the underlying difficulty for proving positivity of Schubert structure constants in an algebraic way is the appearance of negative coefficients during algebraic reduction. We avoid this difficulty by using an equality, called the parent identity in this paper, to relate the parent product and its child products in the induction. This identity is derived from the Monk's rule and only contains positive coefficients if the permutation for the Schubert polynomial has a positive cut. We also show that any product in the inductive process can be normalized to have such a permutation, and each product that reaches some stop condition has its certificate constructed directly.

The roadmap for our inductive proof is as follows. Note that in this roadmap the left Schubert polynomial $\Sc_{\pi}$ in the product $\Sc_{\pi}s_{(m,r)}$ is always arbitrary and the differences lie in the right Schur factor. We construct the positive certificates for the following cases in order, and the construction for the current case depends on the previously proved cases: 
\begin{enumerate}
\item[(1)] Row: the one-row case $s_{(m)}(\p{x}_a)=h_m(\p{x}_a)$.
\item[(2)] Hook: the two-row hook case $s_{(m,1)}(\p{x}_a)$.
\item[(3)] Root$_2$: the special two-row case $s_{(m,2)}(\p{x}_a)$. %
\item[(4)] Root$_r$: the general two-row case $s_{(m,r)}(\p{x}_a)$, and the proof is based on induction on $r$ till it reaches the base case $r=2$. 
\end{enumerate}
Both Root$_2$ and Root$_r$ also include an independent auxiliary assertion for left permutations with additional structures.%

This paper is organized as follows. We first recall the two operators of divided difference and size lifting we frequently use and prove useful properties of them and their composites called the return operators in Section~\ref{sec:operator}. Then we introduce the notion of a positive certificate of a polynomial and show how the certificates pass via the operators in Section~\ref{sec:certificate} and present the fundamental tool of the parent identity in Section~\ref{sec:identity}. After these preparations, we prove the relatively easy Row, Hook, and Root$_2$ cases in Sections~\ref{sec:row}, \ref{sec:hook}, \ref{sec:root2} respectively. The main proof for the product of Schubert times two-row Schur polynomials is presented in Section~\ref{sec:root}, but we need to discuss the technical details for the same and lower layers in the induction first in Sections~\ref{sec:same} and \ref{sec:lower}. In the same setting of positive certificates and using the known positivity of Schubert structure constants, in Section~\ref{sec:another} we introduce a new kind of reduction which combines reduction w.r.t. full Schubert polynomials and the Gr\"{o}bner basis to give another algebraic interpretation for the constants. ~\vspace{3mm}

\noindent{\bf Declaration of AI usage}. All the technical parts of this manuscript are produced by AI (to be precise, ChatGPT). The contributions of the human author include formulating the mathematical problem, understanding all the technical details provided by AI, confirming the correctness of all the results and their proofs, and writing this manuscript in a human-friendly way. As in his previous papers without AI assistance, the human author takes responsibility for everything written in this manuscript. 

\section{Operators and their properties}\label{sec:operator}
We fix an initial size $N$ and work in $P_n=\Z[x_1,\ldots,x_n]$ at each current size $n\le N$. We use one-line notation for permutations. For a permutation $w\in S_n$, the integer $n$ is called its \emph{size}, while its \emph{length} $\ell(w)$ is the number of inversions in $w$. Right multiplication of $w$ by $s_i$ swaps adjacent positions $i,i+1$, and $t_{pq}$ swaps positions $p,q$. The Schubert polynomial for $w$ is denoted by $\Sc_w$, and it is a homogeneous polynomial of degree $\ell(w)$. 

\subsection{Divided difference and size lifting}
Consider the polynomial ring $P_n$. For $i=1,\ldots,n-1$, the operator $\partial_i$ of \emph{divided difference} acts by
\[
 \partial_i:P_n\to P_n,\qquad
 \partial_iF=\frac{F-s_iF}{x_i-x_{i+1}},
\]
where $s_iF$ is the polynomial obtained from $F$ by switching $x_i$ and $x_{i+1}$. The action of divided differences on Schubert polynomials is
\begin{equation*}%
 \partial_i\Sc_w=
 \begin{cases}\Sc_{ws_i},&w(i)>w(i+1),\\0,&w(i)<w(i+1).\end{cases}
\end{equation*}
This implies that divided differences of Schubert polynomials are either Schubert polynomials or zero. %

For any two polynomials $F, G \in P_n$, the Leibniz rule for $\partial_i$ is
\begin{equation}\label{eq:leibniz}
 \partial_i(FG)=(\partial_iF)G+(s_iF)\partial_iG.
\end{equation}
In this paper we are interested in products of the form $\Sc_w F$ with $w\in S_n$. A consecutive interval $B=\{a,a+1,\ldots,b\}$ in $\{1,\ldots,n\}$ is called a \emph{block} of $w$, and $F$ is said to be \emph{symmetric} in $B$ if it is invariant under every permutation of the variables $x_a,\ldots,x_b$. If $F$ is symmetric in a block $B$ of $w$ and there exists a position $i$ such that $w(i) < w(i+1)$ inside $B$, then we know $s_iF=F$ and $\partial_iF=0$, and the Leibniz rule is reduced to $\Sc_wF=\partial_i(\Sc_{ws_i}F)$. %

One can check that the relationships among different divided differences are the following. 
\[
 \partial_i^2=0,\qquad
 \partial_i\partial_j=\partial_j\partial_i\ (|i-j|\geq 2),\qquad
 \partial_i\partial_{i+1}\partial_i
       =\partial_{i+1}\partial_i\partial_{i+1}.
\]
The second equality is called \emph{distant commutation} while the third is called the \emph{braid identity}. Next we prove some basic properties of divided difference operators. 

\begin{proposition}\label{prop:block-commutation}
Let $I_1,\ldots,I_k$ be a partition of $\{1,\ldots,n\}$
into consecutive blocks. For each $a = 1, \ldots, k$, let $W_a$ be a composition of divided difference operators $\partial_i$ with $i,i+1\in I_a$.
Then
\[
    W_aW_b=W_bW_a
    \qquad(a\neq b).
\]
\end{proposition}

\begin{proof}
Let $\partial_i$ and $\partial_j$ be two divided difference operators in $W_a$ and $W_b$ respectively. Since $i,i+1\in I_a$ and $j,j+1\in I_b$, we have $|i-j|\geq 2$, and thus $\partial_i\partial_j=\partial_j\partial_i$. Therefore, every factor of $W_a$ commutes with every factor
of $W_b$, which implies the desired equality.
\end{proof}

\begin{proposition}\label{prop:consecutive-dd}
Let $1\leq p\leq t<n$, and define
\[
    \A_{p,t} :=\partial_p\cdots\partial_t,
    \qquad
    \D_{p,t} :=\partial_t\cdots\partial_p.
\]
Then we have
\begin{align*}
    \A_{p,t}\partial_i &=\partial_{i+1}\A_{p,t} \text{~~for~~} i=p, \ldots, t-1, \qquad \A_{p,t}\partial_t=0,\\
    \D_{p,t}\partial_i &=\partial_{i-1}\D_{p,t} \text{~~for~~} i=p+1, \ldots, t, \qquad \D_{p,t}\partial_p=0.
\end{align*}
\end{proposition}

\begin{proof}
For $i=p, \ldots, t-1$, by distant commutation and the braid relation we have
\begin{equation*}
\A_{p,t}\partial_i =\partial_p\cdots\partial_{i-1} (\partial_i\partial_{i+1}\partial_i) \partial_{i+2}\cdots\partial_t =\partial_p\cdots\partial_{i-1} (\partial_{i+1}\partial_i\partial_{i+1}) \partial_{i+2}\cdots\partial_t = \partial_{i+1}\A_{p,t}.
\end{equation*}
Moreover, $\A_{p,t}\partial_t=0$ follows from $\partial_t^2=0$. The equality for $\D_{p,t}$ can be similarly proved. 
\end{proof}

Let $\Phi_n: S_{n} \rightarrow S_{n+1}$ be the mapping $\Phi_n(w) =(w(1)+1,\ldots,w(n)+1,1)$. Then for a permutation $u \in S_{n+1}$ with $1$ at the tail, $\Phi_n^{-1}(u)$ is a permutation in $S_n$ which is obtained by removing $1$ at the tail and subtracting $1$ from each remaining value. The process of sending $u$ to $\Phi_n^{-1}(u)$ is called \emph{size reduction}. Let $\iota_n:P_n\hookrightarrow P_{n+1}$ be the embedding. Then the operator of \emph{size lifting} for polynomials in $P_n$ is 
$$L_n: P_n \rightarrow P_{n+1}, \qquad L_nF=x_1\cdots x_n \cdot \iota_n(F).$$
When working with different sizes, we use superscripts in parentheses to indicate the size under consideration. For example, \(\partial_i^{(n)}\) denotes the operator of divided difference acting on \(P_n\).

\begin{proposition}\label{prop:schubert-lifting}
Let $v\in S_n$ and $u=\Phi_n(v)\in S_{n+1}$. Then we have $\Sc_u=L_n(\Sc_v)$. In particular, for every $F\in P_n$, we have $\Sc_uF=L_n(\Sc_vF)$.
\end{proposition}

\begin{proof}
Let $w_0^{(n)}$ and $w_0^{(n+1)}$ be the longest permutations in $S_n$ and $S_{n+1}$ respectively and write $M=x_1\cdots x_n$. Then clearly $\Phi_n(w_0^{(n)})=w_0^{(n+1)}$, and by the definition of Schubert polynomials, we have
\begin{equation*}
    \Sc_{w_0^{(n+1)}} =x_1^nx_2^{n-1}\cdots x_n =M(x_1^{n-1}x_2^{n-2}\cdots x_{n-1})=M\Sc_{w_0^{(n)}}.
\end{equation*}

Moreover, for any $w\in S_n$ and each $i=1, \ldots, n-1$, we have $\Phi_n(ws_i)=\Phi_n(w)s_i$, and $i$ is a descent of $w$ if and only if it is a descent
of $\Phi_n(w)$. Choose a sequence of adjacent descent swaps to change $w_0^{(n)}$ to $v$:
\[
    w_0^{(n)}
    \xrightarrow{s_{i_1}}v_1
    \xrightarrow{s_{i_2}}\cdots
    \xrightarrow{s_{i_k}}v.
\]
Then applying the same sequence of swaps to $w_0^{(n+1)}$ gives
\[
    w_0^{(n+1)} = \Phi_n(w_0^{(n)})
    \xrightarrow{s_{i_1}}\Phi_n(v_1)
    \xrightarrow{s_{i_2}}\cdots
    \xrightarrow{s_{i_k}}\Phi_n(v)=u.
\]

Since $M$ is symmetric in $x_i,x_{i+1}$ for each $i=1, \ldots, n-1$,
we have $s_i(M)=M$ and $\partial_iM=0$.
The product rule therefore gives
\[
    \partial_i(MG)
    =(\partial_iM)G+s_i(M)\partial_iG
    =M\partial_iG.
\]
Consequently, by applying the corresponding divided difference operators to the two longest Schubert polynomials, we have
\begin{equation*}
    \Sc_u =\partial_{i_k}\cdots\partial_{i_1} \Sc_{w_0^{(n+1)}} =\partial_{i_k}\cdots\partial_{i_1}
      \bigl(M\Sc_{w_0^{(n)}}\bigr) =M\partial_{i_k}\cdots\partial_{i_1}\Sc_{w_0^{(n)}} =M\Sc_v =L_n(\Sc_v).
\end{equation*}

Finally, for every $F\in P_n$, we have $\Sc_uF=M\Sc_vF =L_n(\Sc_vF)$.
\end{proof}

\subsection{Return operator}
\leavevmode {In our study of the product} $\Sc_{\pi}s_{(m,r)}(\p{x}_a)$ in the polynomial ring $P_N$, we reduce the product to new ones, possibly in a smaller polynomial ring with fewer variables, by applying divided differences and size reductions. In the process of reduction, we will record the corresponding composites of operators to lift everything back to $P_N$, and these composites are called the return operators. 

\begin{definition}\label{def:return-operator}
  A \emph{return operator} $\C:P_n\to P_N$ is a finite composition of
identity operators, divided-difference operators $\partial_i:P_s\to P_s$ with $i~(1\leq i<s)$, and size-lifting operators
$L_s:P_s\to P_{s+1}$, with compatible domains and codomains. %
\end{definition}

\begin{definition}\label{def:port}
Let $\C:P_n\to P_N$ be a return operator. Then an index $i~(1\le i<n)$ is called an \emph{annihilation position} of $\C$ if $\C\partial_i : P_n\to P_N$ is a zero map. 
\end{definition}

\begin{proposition}\label{prop:dd-transfer}
  Let $F_b,\ldots,F_{j} \in P_n$ satisfy $F_{i+1}=\partial_{d_i}F_i$ for $i~(b\leq i<j)$ with $1\leq d_i<n$ and $\C:P_n\to P_N$ be a return operator with annihilation
positions $d_b,\ldots,d_{j-1}$.
Then for any $G\in P_n$ we have
\[
    \C(GF_j)
    =
    \C\bigl(
        (\partial_{d_b}\cdots\partial_{d_{j-1}}G)F_b
    \bigr).
\]
\end{proposition}

\begin{proof}
By the product rule, we have
\[
    GF_{i+1}
    =
    (\partial_{d_i}G)F_i
    +
    \partial_{d_i}\bigl((s_{d_i}G)F_i\bigr).
\]
Since $\C\partial_{d_i}=0$, it follows that $\C(GF_{i+1}) = \C\bigl((\partial_{d_i}G)F_i\bigr)$. Applying this equality successively for $i=j-1,\ldots,b$ gives $\C(GF_j)
    =
    \C\bigl(
        (\partial_{d_b}\cdots\partial_{d_{j-1}}G)F_b
    \bigr)$. 
\end{proof}

\begin{proposition}\label{prop:size-reduction}
Let $1\leq s\leq n\leq N$ and $\C:P_n\to P_N$ be a
return operator. Define $L_s^n=L_{n-1}\cdots L_s$ and $\C'=\C L_s^n$. Then the following statements hold.
\begin{enumerate}
    \item[(1)] For each $i=1, \ldots, s-1$, we have $L_s^n\partial_i^{(s)} =\partial_i^{(n)}L_s^n$. In particular, each annihilation position $i~(1\leq i <s)$ of $\C$
    is also an annihilation position of $\C'$. 

    \item[(2)] Let $v\in S_s$ and $u=(v(1)+n-s,\ldots,v(s)+n-s,n-s,\ldots,1) \in S_n$. Then for any $F\in P_s$, we have $\C(\Sc_u F)=\C'(\Sc_v F)$.

    \item[(3)] All comparisons between the retained entries of $u$ are preserved in $v$.
\end{enumerate}
\end{proposition}

\begin{proof}
For each $k~(s\leq k<n)$ and $i~(1\leq i<s)$, the factor $x_1\cdots x_k$ is symmetric in $x_i$ and $x_{i+1}$. Then the product rule gives $L_k\partial_i^{(k)}
    =\partial_i^{(k+1)}L_k$, and iterating this identity gives (1). In particular, if
$\C\partial_i^{(n)}=0$, then $\C'\partial_i^{(s)} =\C L_s^n\partial_i^{(s)} =\C\partial_i^{(n)}L_s^n =0$.

Applying the operators of size lifting successively gives $\Sc_u=L_s^n(\Sc_v)$, and for any $F\in P_s$ we have $\Sc_u F=L_s^n(\Sc_v F)$. Applying $\C$ to both sides gives (2).

Finally, every retained entry of $u$ is decreased by $n-s$
in $v$. Therefore, all comparisons between these entries
are preserved, proving (3).
\end{proof}

\section{Algebraic positive certificate}\label{sec:certificate}

In $P_n$ we use $\p{x}_a$ to denote the variables $x_1, \ldots, x_a$ for $a~(1\leq a \leq n)$. Let $I_n=(e_1(\p{x}_n),\ldots,e_n(\p{x}_n))$ be the ideal in $P_n$ generated by the elementary symmetric polynomials in $\p{x}_n$. We will work in the quotient ring $A_n=P_n/I_n$, which is isomorphic to the cohomology ring of the complete flag variety. Let $h_t(\p{x}_a)$ be the complete homogeneous polynomial of degree $t$ in $\p{x}_a$ for $t>0$. Set $h_0=1$, $h_t=0$ for $t<0$, and $h_t(\p{x}_0)=0$ for $t>0$. Write $g_i^{(n)}=h_{n-i+1}(\p{x}_i)$ for $i=1, \ldots, n$. Then the set $\{g_1^{(n)},\ldots,g_n^{(n)}\}$ forms a reduced monic Gr\"obner basis of $I_n$ in the order below (cf.~\cite[Proposition 2.1]{MoraSala2003}), and we write $\gbvec^{(n)}=(g_1^{(n)},\ldots,g_n^{(n)})$.

Throughout the paper we use graded reverse lexicographic order with $x_n>\cdots>x_1$. That is, for two monomials $\p{x}^\alpha$ and $\p{x}^\beta$ in $P_n$ with $\alpha=(\alpha_1,\ldots,\alpha_n)$ and $\beta = (\beta_1, \ldots, \beta_n)$,  we have $\p{x}^\alpha \succ \p{x}^\beta$ if and only if $|\alpha|>|\beta|$ or $|\alpha|=|\beta|$ and the first differing entry has $\alpha_i<\beta_i$. For a polynomial $F \in P_n$, its \emph{leading monomial} is the largest one w.r.t. $\succ$ and denoted by $\ini(F)$. Then we know that $\ini(g_i^{(n)}) = x_i^{n-i+1}$, and their other monomials have exponents $0\le\alpha_i\le n-i$ for $i=1, \ldots, n$.

\begin{definition}[Positive certificate]\label{def:certificate}
A \emph{positive certificate} of a polynomial $F\in P_n$
is a pair $(\sum_{w\in \mathcal W}c_w\Sc_w, \Avec)$ with $\mathcal W \subseteq S_n$, $c_w\in\Z_{> 0}$ and $\Avec\in P_n^n$ such that
\begin{equation}\label{eq:certificate}
    F=\sum_{w\in \mathcal W}c_w\Sc_w+\Avec\cdot\gbvec^{(n)}.
\end{equation}
The polynomial $\sum_{w\in \mathcal W}c_w\Sc_w$ and the vector $\Avec$ are called the
\emph{Schubert sum} and the \emph{ideal vector} of the certificate, respectively. 
\end{definition}

The set $\mathcal W$ is allowed to be empty and then the positive certificate only involves the ideal vector. Unlike the positive coefficient $c_w$ w.r.t. the Schubert polynomial $\Sc_w$, the polynomials in $\Avec$ are not necessarily positive ones. In fact, when we send the positive certificate in $P_n$ to the quotient $A_n$, the terms $\Avec\cdot\gbvec^{(n)}$ will vanish. Positivity only means the positive coefficients of the Schubert polynomials in the certificate. For a polynomial $J \in I_n$, its positive certificate only has the ideal vector and it can be obtained by reduction modulo $g_1^{(n)},\ldots,g_n^{(n)}$.

This paper proves that the positive certificate can always be constructed for the product $\Sc_{\pi}s_{(m,r)}(\p{x}_a)$ of a Schubert polynomial for an arbitrary permutation $\pi\in S_N$ and a two-row Schur polynomial with $m\ge r\ge2$, $a\ge3$, and $N\ge a+m$. In the inductive proofs, we need to deal with the construction of positive certificates of products $\Sc_u F$, where $u\in S_n$ and $F$ can be a Schur polynomial (with at most two rows) and its successive derivatives. In the following subsections, we first clarify three special cases for which the positive certificates are known explicitly and then how the certificates pass from one product to another via operators. 

\subsection{Three kinds of stops for positive certificates}
\label{sec:stop}
In our inductive proofs, the certificate construction is reduced to a new product $\Sc_uF$ for $u \in S_n$, and we immediately stop the induction for $\Sc_uF$ if it reaches the following three kinds of stop conditions for which the positive certificate is explicitly known. 

\begin{enumerate}
\item[(1)] Unit stop: When $F = h_0(\p{x}_a)=1$, then $\Sc_uF = \Sc_u$, and the positive certificate for it is clearly $\Sc_u$ itself, with a zero ideal vector. This unit stop will only be reached in the Row case, and it is worth mentioning that at this stop the length of the resulting Schubert polynomial $\Sc_u$ is equal to the degree of the product $\Sc_uF$ trivially. 
\item[(2)] Degree stop: Note that in $A_n$, the maximum degree that a nonzero homogeneous class can have is $D_n := \binom{n}{2}$. With $\Sc_u$ and $F$ both being homogeneous, if $\deg(\Sc_u) + \deg(F) = \ell(u) + \deg(F) > D_n$, then we know that $\Sc_uF \in I_n$, for reducing $\Sc_uF$ with our homogeneous Gr\"obner basis $\p{g}^{(n)}$ will not change the degree unless the reduction gives zero. As a polynomial in $I_n$, its certificate only involves the ideal vector which can be computed via reduction modulo $\p{g}^{(n)}$.  
\item[(3)] Size stop: Note that for $h_t(\p{x}_k)$ with $t+k =n+1$, we have $h_t(\p{x}_k)=g_k^{(n)}$. As a result, when $F$ is in the form
\begin{equation*}
 F=\sum_{\alpha}\varepsilon_\alpha C_\alpha
       h_{d_\alpha}(\p{x}_{k_\alpha}),\qquad
 d_\alpha\ge1,\quad 1\le k_\alpha\le n,\quad
 d_\alpha+k_\alpha=n+1,
\end{equation*}
where $\varepsilon_\alpha\in\{+1,-1\}$ and $C_\alpha\in P_n$, every summand has a factor of $h_{d_\alpha}(\p{x}_{k_\alpha})$ which is equal to a polynomial in $\p{g}^{(n)}$, and thus the positive certificate, which does not involve the Schubert sum part, is 
\begin{equation*}
 \Sc_uF=\sum_{i=1}^n \left(\Sc_u\sum_{\alpha:\,k_\alpha=i}
                 \varepsilon_\alpha C_\alpha \right) g_i^{(n)}.
             \end{equation*}
             The expression $F=\sum_{\alpha}\varepsilon_\alpha C_\alpha
       h_{d_\alpha}(\p{x}_{k_\alpha})$ we use for $F$ here is the general form. In our specific inductive proofs, we will have different, simpler forms for $F$.
\end{enumerate}

A product $\Sc_uF$ is said to \emph{reach a stop} if it satisfies one of the three stop conditions above. In our inductive proofs, whenever a new product is produced, we always check whether it reaches a stop first. If so, its positive certificate can be directly constructed as shown above. 

\subsection{How the positive certificates pass via operators}
\subsubsection{Divided difference}\label{sec:pass-difference}
\leavevmode {For fixed} $i~(1\le i<n)$, we clarify the relationship between the certificates of $F$ and $\partial_iF$, and first study the relationship between their ideal vectors below. 

\begin{proposition}\label{prop:pass-difference}
  The generators of $I_n$ satisfy $\partial_i g_j^{(n)}=\ind_{j=i}g_{i+1}^{(n)}$, and the map $\mathcal U_i:P_n^n\to P_n^n$ that sends the ideal vector $\mathbf A = (A_1, \ldots, A_n)$ of $F\in P_n$ to that of $\partial_i F$ is 
\begin{equation}\label{eq:U}
(\mathcal U_i\mathbf A)_j=\partial_iA_j +\ind_{j=i+1}s_i(A_i),\qquad1\le j\le n.
\end{equation}
  \end{proposition}

  \begin{proof}
    We study $\partial_i g_j^{(n)}$ in the following three cases. (Case 1: $j<i$) The variables $\p{x}_j$ contain neither $x_i$ nor $x_{i+1}$, and thus $s_ig_j^{(n)}=g_j^{(n)}$ and $\partial_i g_j^{(n)}=0$. (Case 2: $j>i$) The variables $\p{x}_j$ contain both variables and $g_j^{(n)}$ is symmetric in $x_i$ and $x_{i+1}$, so again $\partial_i g_j^{(n)}=0$.

    (Case 3: $j=i$) By multiplying geometric series we obtain the following characterization of the complete homogeneous polynomials as coefficients 
\[
 \sum_{d\ge0}h_d(\p{x}_k)z^d=\prod_{a=1}^k(1-x_az)^{-1}.
\]
Set $\mathcal H_i(z) :=\prod_{a=1}^i(1-x_az)^{-1}$. Then we have 
\begin{equation*}
 \partial_i\mathcal H_i(z) =\frac{\prod_{a=1}^{i-1}(1-x_az)^{-1}}{x_i-x_{i+1}}
     \left(\frac1{1-x_iz}-\frac1{1-x_{i+1}z}\right) =\frac{z\prod_{a=1}^{i-1}(1-x_az)^{-1}}{(1-x_iz)(1-x_{i+1}z)}
 =z\mathcal H_{i+1}(z).
\end{equation*}
By comparing the coefficients of $z^d$ on both sides, we have $\partial_i h_d(\p{x}_i)=h_{d-1}(\p{x}_{i+1})$ for any $d \geq 1$. Setting $d=n-i+1$ gives $ \partial_i g_i^{(n)} =h_{n-i}(\p{x}_{i+1})=g_{i+1}^{(n)}$.

By the Leibniz rule and the identity proved above, we have 
\begin{align*}
\partial_i(\sum_{j=1}^n A_jg_j^{(n)})
&=\sum_{j=1}^n
  \left((\partial_iA_j)g_j^{(n)}
  +s_i(A_j)\partial_i g_j^{(n)}\right) =\sum_{j=1}^n(\partial_iA_j)g_j^{(n)}
  +s_i(A_i)g_{i+1}^{(n)}\\
&=\sum_{j=1}^n
  \left(\partial_iA_j+\ind_{j=i+1}s_i(A_i)\right)g_j^{(n)}.
\end{align*}
This proves the proposition. 
  \end{proof}

  Note that in the proof we have $\partial_i h_d(\p{x}_i)=h_{d-1}(\p{x}_{i+1})$ for any $d \geq 1$. In fact, for $d\geq1$ and $1\leq i<n$, we have
\[
    \partial_k h_d(\p{x}_i)=
    \begin{cases}
        h_{d-1}(\p{x}_{i+1}), & k=i,\\
        0, & k\neq i,
    \end{cases}
    \qquad 1\leq k<n.
\]
Indeed, when $k<i$, the polynomial $h_d(\p{x}_i)$ is symmetric in $x_k$ and $x_{k+1}$, and when $k>i$, it involves neither of these two variables. In both cases,
we have $\partial_k h_d(\p{x}_i)=0$. We will frequently use this observation later in this paper. 

  Suppose that the positive certificate of $F$ is $F=\sum_{w\in \mathcal W}c_w\Sc_w+\Avec\cdot\gbvec^{(n)}$. Then by Proposition~\ref{prop:pass-difference} we have 
$$\partial_i F=\sum_{w\in \mathcal W}c_w\partial_i\Sc_{w} + (\mathcal U_i\Avec)\cdot\gbvec^{(n)}.$$
Note that each $\partial_i\Sc_{w}$ is either a Schubert polynomial or zero according to whether $w(i)>w(i+1)$. Let
\[
    \bar{\mathcal W}=\{ws_i:w\in\mathcal W,\ w(i)>w(i+1)\}.
\]
For each $\bar{w}\in \bar{\mathcal W}$, set $\bar{c}_{\bar{w}}=c_{\bar{w}s_i}$. Then $\bar{c}_{\bar{w}}>0$ and the positive certificate of $\partial_iF$ is
\[
    \partial_iF
    =\sum_{\bar{w}\in \bar{\mathcal W}} \bar{c}_{\bar{w}}\Sc_{\bar w}
    +(\mathcal U_i\Avec)\cdot\gbvec^{(n)}.
\]

\subsubsection{Size lifting}\label{sec:pass-lifting}
Let $u \in S_{n+1}$ be a permutation with $1$ at the tail. Then the construction of the positive certificate of $\Sc_uF$ for $u \in S_{n+1}$ will be reduced to that of $\Sc_{\bar u}F$, where $\overline{u} := \Phi_n^{-1}(u) \in S_n$. If $F$ does not involve $x_{n+1}$, then we have $\Sc_uF=L_{n}(\Sc_{\bar u}F)$ by Proposition~\ref{prop:schubert-lifting}, and next we clarify how the operator $L_n$ passes the certificate. We know from Proposition~\ref{prop:schubert-lifting} that $L_n\Sc_w^{(n)}=\Sc_{\Phi_n(w)}^{(n+1)}$. 

\begin{proposition}\label{prop:lift}
  Let $n~(1\leq n<N)$ be an integer. Then the map $\Lambda_n:P_n^n\to P_{n+1}^{n+1}$ that sends the ideal vector $\Avec = (A_1, \ldots, A_n)$ of $F\in P_n$ to that of $L_nF\in P_{n+1}$ is
\begin{equation}\label{eq:Lambda}
 \begin{split}
 (\Lambda_n\Avec)_j&=(x_1\cdots x_{j-1})
       \sum_{i=j}^n(-1)^{i-j}(x_{i+1}\cdots x_n)\iota_n(A_i),\quad j\le n,\\
 (\Lambda_n\Avec)_{n+1}&=0.
 \end{split}
\end{equation}
\end{proposition}

\begin{proof}

In the complete homogeneous polynomial $h_d(\p{x}_i)$, separating monomials according to whether they contain $x_i$ gives
\begin{equation}\label{eq:hrec}
x_i h_{d-1}(\p{x}_i) = h_d(\p{x}_i) - h_d(\p{x}_{i-1}).
\end{equation}
For size $n$, set $T_i :=(x_1\cdots x_i)h_{n-i+1}(\p{x}_i)$ for $i=1, \ldots, n$ and $T_0 :=0$. Take $d=n-i+2$ in~\eqref{eq:hrec}. Since
$g_i^{(n+1)}=h_{n-i+2}(\p{x}_i)$, multiplication by $x_1\cdots x_{i-1}$
yields $(x_1\cdots x_{i-1})g_i^{(n+1)}=T_{i-1}+T_i$, and thus $T_i=(x_1\cdots x_{i-1})g_i^{(n+1)}-T_{i-1}$.
Repeated use of this inductive relationship implies $T_i=\sum_{j=1}^i(-1)^{i-j}(x_1\cdots x_{j-1})g_j^{(n+1)}$, which leads to 
\begin{equation*}\label{eq:generator}
 L_ng_i^{(n)} = (x_{i+1}\cdots x_n)T_i
  =(x_{i+1}\cdots x_n)
     \sum_{j=1}^i(-1)^{i-j}(x_1\cdots x_{j-1})g_j^{(n+1)}.
\end{equation*}
Then we have 
\begin{align*}
  L_n(\sum_{i=1}^nA_i g_i^{(n)}) &=\sum_{i=1}^n\iota_n(A_i)L_ng_i^{(n)} =\sum_{i=1}^n\sum_{j=1}^i
 (-1)^{i-j}(x_1\cdots x_{j-1})(x_{i+1}\cdots x_n)
          \iota_n(A_i)g_j^{(n+1)}\\
 &=\sum_{j=1}^n\left[
 (x_1\cdots x_{j-1})\sum_{i=j}^n(-1)^{i-j}
 (x_{i+1}\cdots x_n)\iota_n(A_i)\right]g_j^{(n+1)}.
\end{align*}
The bracket is precisely $(\Lambda_n\mathbf A)_j$. %
  \end{proof}

Let $F\in P_n$ and suppose that we have a positive certificate $\Sc_{\bar u}F =\sum_{w\in\mathcal W}c_w\Sc_w^{(n)}  +\Avec^{(n)}\cdot\gbvec^{(n)}$ with $\bar u\in S_n$ and $u=\Phi_n(\bar u)\in S_{n+1}$. Let
\[
    \bar{\mathcal W}
    =\{\bar w=\Phi_n(w):w\in\mathcal W\}.
\]
For each $\bar w\in\bar{\mathcal W}$, set
$\bar c_{\bar w}=c_{\Phi_n^{-1}(\bar w)}$. Then
$\bar c_{\bar w}>0$ and, by applying the size lifting
operator $L_n$, we have
\[
    \Sc_uF
    = L_{n}(\Sc_{\bar u}F) = \sum_{\bar w\in\bar{\mathcal W}}
    \bar c_{\bar w}\Sc_{\bar w}^{(n+1)}
    +(\Lambda_n\Avec^{(n)})\cdot\gbvec^{(n+1)}.
\]

For a return operator $\C:P_n\to P_N$ as a composite of operators, let $\widehat{\C}:P_n^n\to P_N^N$ be the composite of the corresponding maps $\mathcal U_i$ and $\Lambda_s$ in the same order of the operators and at the respective sizes. Then by Propositions~\ref{prop:pass-difference} and~\ref{prop:lift}, we have $\C(\Avec\cdot\gbvec^{(n)})=(\widehat{\C}\Avec)\cdot\gbvec^{(N)}$. A return operator proved to be a zero map only returns the zero certificate, while a certificate with an empty Schubert sum still requires its ideal vector.

\subsubsection{Multiplication with two one-row Schur polynomials}\label{sec:pass-multiplication}

Let $A=h_\alpha(\p{x}_b)$ and $B=h_\beta(\p{x}_c)$. Suppose that we have the positive certificate $\Sc_uA=\sum_{w\in\mathcal W}c_w\Sc_w +\mathbf V\cdot\p{g}^{(n)}$, and for each $w\in\mathcal W$, we also have the positive certificate $\Sc_wB=\sum_{v\in\mathcal W_w}c_{w,v}\Sc_v +\mathbf W_w\cdot\p{g}^{(n)}$. Let 
\[
    \bar{\mathcal W}
    =\bigcup_{w\in\mathcal W}\mathcal W_w,
    \qquad
    \bar c_v=
    \sum_{\substack{w\in\mathcal W, v\in\mathcal W_w}}
    c_wc_{w,v}.
\]
Clearly $\bar c_v>0$ for each $v\in\bar{\mathcal W}$.
Then the positive certificate of $\Sc_uAB$ can be
constructed as
\begin{equation}\label{eq:two-rows}
    \Sc_uAB
    =\sum_{v\in\bar{\mathcal W}}\bar c_v\Sc_v
    +\left(B\mathbf V+
    \sum_{w\in\mathcal W}c_w\mathbf W_w\right)
    \cdot\p{g}^{(n)}.
\end{equation}

\section{Parent identity at a positive cut}\label{sec:identity}

In this section, we present an inductive relationship between products, and this relationship is fundamental in this paper to preserve the positivity of the coefficients in the induction. For any polynomial $F \in P_n$, we denote its image in $A_n$ by $\overline{F}$. 

\subsection{\texorpdfstring{Signed formula from Monk's rule}{Signed formula from Monk's rule}}
For any integer $i~(1\le i<n)$, set $\xi_i=\overline{x_1+\cdots+x_i}$. Then Monk's rule gives the multiplication $\xi_i\overline{\Sc_u}$ in $A_n$ as
\begin{equation*}%
 \xi_i\overline{\Sc_u}
 =\sum_{\substack{p\le i<q\le n\\ut_{pq}\gtrdot u}}
       \overline{\Sc_{ut_{pq}}}\qquad(1\le i<n),
\end{equation*}
where the symbol $\gtrdot$ denotes the upward cover relation in the strong Bruhat order: $ut_{pq}\gtrdot u$ if and only if $\ell(ut_{pq}) = \ell(u)+1$, or equivalently $u(p)<u(q)$ and there is no $k~(p<k<q)$ such that $u(p)<u(k)<u(q)$. 

Set $\xi_0=\xi_n=0$ in $A_n$. Since $\overline{x_i}=\xi_i-\xi_{i-1}$, we have $\overline{x_i-x_{i+1}}=2\xi_i-\xi_{i-1}-\xi_{i+1}$. 
Applying Monk's rule to the three summands gives us
\begin{equation}\label{eq:root}
 \overline{x_i-x_{i+1}} \cdot \overline{\Sc_u}
 =\sum_{\substack{p<q\le n\\ut_{pq}\gtrdot u}}
 c_i(p,q)\overline{\Sc_{ut_{pq}}},
\end{equation}
where the coefficient for an upward cover
$ut_{pq}$ is
$$
 c_i(p,q)=2\ind_{p\le i<q}-\ind_{p\le i-1<q}-\ind_{p\le i+1<q}=\delta_{i,p}-\delta_{i,q}-\delta_{i+1,p}+\delta_{i+1,q}.
$$ 
Here $\delta_{a,b}$ is $1$ when $a=b$ and $0$ otherwise.

In particular, the coefficient $c_i(p,q)$ can only take the values $2$, $1$, $-1$, and $0$ in all the cases as shown in the table below. 

\begin{center}
\renewcommand{\arraystretch}{1.19}
\begin{tabular}{@{}lc@{}}
Positions exchanged & Coefficient $c_i(p,q)$\\
$(i,i+1)$ & $2$\\
$(i,q)$ with $q>i+1$ & $+1$\\
$(p,i+1)$ with $p<i$ & $+1$\\
$(p,i)$ with $p<i$ & $-1$\\
$(i+1,q)$ with $q>i+1$ & $-1$\\
All remaining pairs & $0$\\
\end{tabular}
\end{center}

\subsection{Positive cut and parent identity}

\begin{definition}
Let $u$ be a permutation such that $1$ is not at the end and the largest value of $u$ after $1$ sits immediately to its right: $u(i)=1$ and $u(i+1)=\max_{q\ge i+1}u(q)$. Then the position $i$ is called a \emph{positive cut} of $u$.
\end{definition}

It is clear that a permutation has at most one positive cut. Let $u$ be a permutation with a positive cut at $i$. Then for $(p,i)$ with $p<i$ there is no upward cover since $u(i)=1$, and for $(i+1,q)$ with $q>i+1$ there is none either since $u(i+1)$ is the maximum of the suffix, and thus all the remaining nonzero coefficients are positive. Define the following set for $u$ with a positive cut at $i$: 
\[
 \mathcal E_i(u) :=
 \{ut_{p,i+1}:p<i,\ ut_{p,i+1}\gtrdot u\}
 \ \cup\
 \{ut_{i,q}:q>i+1,\ ut_{i,q}\gtrdot u\}.
\]
The set above covers all the permutations whose coefficients in \eqref{eq:root} are $1$. The pairs of the form $(p, i+1)$ in the former subset of $\mathcal E_i(u)$ are called \emph{front covers}, while the pairs $(i, q)$ in the latter are called \emph{end covers}. Let $v=us_i$. Then the equality \eqref{eq:root} can be written as 
\[
 \overline{x_i-x_{i+1}} \cdot \overline{\Sc_u}
 =2\overline{\Sc_v}+\sum_{z\in \mathcal E_i(u)}\overline{\Sc_z}.
\]
Going back to $P_n$, we define 
\begin{equation*} %
J_{u,i} := (x_i-x_{i+1}) \Sc_u-2\Sc_v -\sum_{z\in\mathcal E_i(u)}\Sc_z.
\end{equation*}
Then we have $J_{u,i}\in I_n$. %

The following relationship, called the \emph{parent identity}, among the products of Schubert polynomials and other polynomials is the theoretical foundation for our induction to derive positive certificates, for on the right-hand side of the equality all the child products occur with coefficient $+1$, and the term $J_{u,i}G$ is recorded in the ideal vector.

\begin{proposition}[Parent identity]\label{prop:parent}
Let $i$ be a positive cut of $u \in S_n$ and $v=us_i$. For any $F\in P_n$, write $G=\partial_iF$. Then we have
\begin{equation}\label{eq:parent}
 \Sc_uF=\partial_i(\Sc_vF)+\Sc_vG
            +\sum_{w\in\mathcal E_i(u)}\Sc_wG+J_{u,i}G.
\end{equation}
\end{proposition}

\begin{proof}
  The permutation $v=us_i$ has a descent at $i$, so $\partial_i\Sc_v=\Sc_u$, which implies $\partial_i(\Sc_vF)=\Sc_uF+(s_i\Sc_v)G$. For the polynomial $s_i\Sc_v$, from the divided difference we have
  \begin{align*}
 s_i\Sc_v &=\Sc_v-(x_i-x_{i+1})\partial_i\Sc_v =\Sc_v-(x_i-x_{i+1})\Sc_u\\
 &=\Sc_v-\left(2\Sc_v+\sum_{w\in\mathcal E_i(u)}\Sc_w+J_{u,i}\right) =-\Sc_v-\sum_{w\in\mathcal E_i(u)}\Sc_w-J_{u,i}.
\end{align*}
Therefore \[
  \partial_i(\Sc_vF)=\Sc_uF-\Sc_vG
       -\sum_{w\in\mathcal E_i(u)}\Sc_wG-J_{u,i}G,
     \]
and the identity follows by rearrangement. 
\end{proof}

The product $\Sc_uF$ on the left-hand side of \eqref{eq:parent} is called the \emph{parent}. The first product $\Sc_vF$ on the right-hand side is called the \emph{same-right child}, for the right factor is the same polynomial $F$, and its certificate is returned to the parent via the operator $\partial_i$. The products $\Sc_vG$ and $\Sc_wG$ for $w\in\mathcal E_i(u)$ are all called \emph{derivative children}, for the right factor is the derivative $G$, and, in particular, the one $\Sc_vG$ is called the \emph{adjacent} derivative child. The product $J_{u,i}G$ vanishes in the quotient ring $A_n$ with $J_{u,i}\in I_n$.

Furthermore, in the parent identity~\eqref{eq:parent}, suppose
that we know the positive certificates $(Q_{v,F},\Avec_{v,F})$
of $\Sc_vF$, $(Q_v,\Avec_v)$ of $\Sc_vG$, and
$(Q_w,\Avec_w)$ of $\Sc_wG$ for all $w\in\mathcal E_i(u)$.
Suppose also that the ideal vector of $J_{u,i}$ is
$\p{\Gamma}_{u,i}$, obtained by Gr\"obner reduction of $J_{u,i}$. Then the positive certificate $(Q,\Avec)$ of $\Sc_uF$ is
given by
$$ Q=\partial_iQ_{v,F}+Q_v+ \sum_{w\in\mathcal E_i(u)}Q_w, \qquad \Avec=\mathcal U_i\Avec_{v,F}+\Avec_v+\sum_{w\in\mathcal E_i(u)}\Avec_w+\p{\Gamma}_{u,i}G.$$
Here the Schubert sum $Q$ is obtained by removing the Schubert
polynomials whose divided differences are zero and collecting
the coefficients of identical Schubert polynomials. Thus every
Schubert polynomial in its support has a positive integer
coefficient.

\subsection{Illustrative example}

Consider $u=2143\in S_4$ and $F=h_1(\p{x}_2)=x_1+x_2$.
Clearly $u$ has a positive cut at $i=2$. The three upward
covers involved in the parent identity are
\[
\begin{array}{c|c|c}
\text{Type of cover} & \text{Transposition} & \text{Permutation}\\
\hline
\text{Adjacent cover} & t_{23} & 2413\\
\text{Front cover} & t_{13} & 4123\\
\text{End cover} & t_{24} & 2341
\end{array}
\]
The corresponding Schubert polynomials are
\[
    \Sc_{2413}=x_1x_2(x_1+x_2),\qquad
    \Sc_{4123}=x_1^3,\qquad
    \Sc_{2341}=x_1x_2x_3.
\]
Since $\Sc_{2143}=\partial_2\Sc_{2413}$, we have
$\Sc_{2143}=x_1(x_1+x_2+x_3)$. By direct computation, we have
\[
    (x_2-x_3)\Sc_{2143}
    =2\Sc_{2413}+\Sc_{4123}+\Sc_{2341}
    -x_1g_3^{(4)},
\]
and thus $J_{u,2}=-x_1g_3^{(4)}$, and its ideal vector is $\p{\Gamma}_{u,2}=(0,0,-x_1,0)$.

Now $G=\partial_2F=1$. Applying the parent
identity~\eqref{eq:parent} gives
\[
    \Sc_{2143}(x_1+x_2)
    =\partial_2\bigl(\Sc_{2413}(x_1+x_2)\bigr)
    +\Sc_{2413}+\Sc_{4123}+\Sc_{2341}
    -x_1g_3^{(4)}.
\]
For the same-right child, we have
\begin{equation*}
    \Sc_{2413}(x_1+x_2) =x_1x_2(x_1+x_2)^2 =\Sc_{3412}-g_1^{(4)}+x_1g_2^{(4)},
\end{equation*}
where $\Sc_{3412}=x_1^2x_2^2$. Thus its positive certificate
is given by the Schubert sum $\Sc_{3412}$ and the ideal vector $\Avec_{v,F}=(-1,x_1,0,0)$. Applying $\partial_2$ to the Schubert sum and $\mathcal U_2$
to the ideal vector, respectively, we obtain $\partial_2\Sc_{3412}=\Sc_{3142}$ and $\mathcal U_2\Avec_{v,F}=(0,0,x_1,0)$. Since $G=1$, each derivative child is already a Schubert
polynomial, with zero ideal vector. Therefore the ideal
vector of the parent is $\Avec=(0,0,x_1,0)+(0,0,-x_1,0)=(0,0,0,0)$. Finally, the positive certificate of $\Sc_{2143}(x_1+x_2)$
is 
\[
    \Sc_{2143}(x_1+x_2)
    =\Sc_{3142}+\Sc_{2413}+\Sc_{4123}+\Sc_{2341}.
\]
\section{Row: one-row Schur polynomial}\label{sec:row}

\subsection{General strategy in our inductive proofs}

As explained in the introduction, we show how to construct the positive certificate of the product $\Sc_uF$ for the four cases of $F$ in order: Row for a one-row Schur polynomial $s_{(m)}(\p{x}_a)$, Hook for a two-row hook Schur polynomial $s_{(m,1)}(\p{x}_a)$, Root$_2$ for a two-row Schur polynomial in the special form $s_{(m, 2)}(\p{x}_a)$, and Root$_r$ for the general two-row Schur polynomial $s_{(m, r)}(\p{x}_a)$.

The proofs we present for these four cases all use induction on the current product $\Sc_uF$ we are dealing with, and we check three conditions in order so that the induction always works:
\begin{enumerate}
\item[(1)] First check whether $\Sc_uF$ reaches a stop as presented in Section~\ref{sec:stop}: if so, then the positive certificate can be constructed directly.
\item[(2)] If (1) does not work, check whether $\Sc_uF$ falls into a proven case for which the way to construct the positive certificates is known.
\item[(3)] If (2) does not work, prove that $\Sc_uF$ is still a valid product for the current case and its measure decreases strictly so that the induction applies. 
\end{enumerate}

Of the three stop conditions presented in Section~\ref{sec:stop}, the unit stop only happens for the Row case, the degree one is the same for all four cases, and the size one has different expressions in the cases. %

The fundamental idea in all the inductive proofs is to use the parent identity \eqref{eq:parent}
\begin{equation*}
 \Sc_uF=\partial_i(\Sc_vF)+\Sc_vG
            +\sum_{w\in\mathcal E_i(u)}\Sc_wG+J_{u,i}G,
\end{equation*}
where $G=\partial_iF$, to reduce the construction of the positive certificate of the parent product $\Sc_uF$ to that of the same-right product $\Sc_vF$ and derivative products $\Sc_wG$ for $w\in\{v\}\cup\mathcal E_i(u)$. The right-hand side of the parent identity only involves positive coefficients for the part of Schubert polynomials, and this guarantees the positivity of our certificate. To use the parent identity, we need to have a permutation $u$ with a positive cut, and this is achieved by a normalization process via successive use of divided differences and size reduction. 

We first prove the Row case, and in this case we do not have any proven case in (2) above to test. In particular, we will detail the normalization process which works for all the following cases. 

\subsection{The proof}

We first show how to construct the algebraic positive certificate for the product $\Sc_{\pi}s_{(m)}(\p{x}_a)$ for any $\pi\in S_N$ and $N \geq a+m$. Now we have $s_{(m)}(\p{x}_a) = h_m(\p{x}_a)$. In this particular case, one can see that any product $\Sc_uF$ produced in the reduction has a right factor $F$ in the form of a complete homogeneous polynomial: we start with $s_{(m)}(\p{x}_a)$ and the divided difference of any complete homogeneous polynomial is either still such a polynomial or $0$. 

By the Grassmannian formula for Schubert
polynomials, the one-row Schur polynomial
$s_{(t)}(\p{x}_p)=h_t(\p{x}_p)$ corresponds to the Grassmannian
permutation $v\in S_n$ with Lehmer code
\[
c(v)=
\bigl(
\underbrace{0,\ldots,0}_{p-1},
\underbrace{t}_{\text{position }p},
\underbrace{0,\ldots,0}_{n-p}
\bigr).
\]
The entry $t$ counts the values to the right of position $p$
that are smaller than $v(p)$. Since there are $n-p$ positions
to its right, this is a valid Lehmer code precisely when $t\leq n-p$. As a result, we define the \emph{required size} of $h_t(\p{x}_p)$ to be $p+t$, and a product $\Sc_u h_t(\p{x}_p)$ with $u\in S_n$ is called a \emph{valid Row product} if $n\geq p+t$.

Let $\Sc_uh_t(\p{x}_p)$ with $u\in S_n$ and $p+t \leq n \leq N$ be the current product. We first clarify the size stop for the product and then the normalization process to turn $u$ into another permutation with a positive cut.

{\bf Size stop}. For the Row case, the condition for the size stop is that the required size $t+p$ of $h_t(\p{x}_p)$ becomes $n+1$. Under such a condition, we have $h_t(\p{x}_p) = g_p^{(n)}$, and the positive certificate of the current product $\Sc_uh_t(\p{x}_p)$ is immediately known. Note that taking a divided difference $\partial_ph_t(\p{x}_p) = h_{t-1}(\p{x}_{p+1})$ keeps the required size $t+p = (t-1)+(p+1)$, and thus the only way to reach the condition $t+p=n+1$ is to reduce the size $n$ for $u$ from $\Phi(u) \in S_{n+1}$ when the tail of $\Phi(u)$ is $1$ in the normalization process described below. 

{\bf Normalization}. If $\Sc_uh_t(\p{x}_p)$ does not reach a stop, then we perform the following normalization process. Note that the right factor $h_t(\p{x}_p)$ is symmetric separately in its variables $x_1, \ldots, x_p$ and the variables $x_{p+1}, \ldots, x_n$ which it trivially does not involve. Therefore for any $i$ in $\{1, \ldots, p-1\}$ and $\{p+1, \ldots, n-1\}$ such that $u(i) < u(i+1)$, we have $\partial_i(h_t(\p{x}_p)) = 0$, and thus the Leibniz rule is reduced to $\Sc_uh_t(\p{x}_p)=\partial_i(\Sc_{us_i}h_t(\p{x}_p))$. Now divide $u$ into two blocks: the first consists of its first $p$ positions and the second consists of the last $n-p$ positions. We use adjacent swaps inside these two blocks of $u$ to make the values decrease inside each block. Denote by $\bar{u}$ the resulting permutation, and let $s_{i_1}, \ldots, s_{i_k}$ be the list of swaps we apply in order to $u$ to obtain $\bar{u}$. Then we have $\Sc_u h_t(\p{x}_p)=\partial_{i_1}\cdots \partial_{i_k}(\Sc_{\bar{u}}h_t(\p{x}_p))$. To construct the positive certificate of $\Sc_u h_t(\p{x}_p)$, it suffices to construct that of $\Sc_{\bar{u}}h_t(\p{x}_p)$ and apply successive divided differences to it, as described in Section~\ref{sec:pass-difference}. 

For $\bar{u}$, there are two cases for the position of $1$ in it. (1) When $\bar{u}(p)=1$, then $\bar{u}$ is a permutation with a positive cut at $p$, and we finish the normalization process. (2) Otherwise $\bar{u}(n)=1$, then send $\bar{u} \in S_n$ to $\tilde{u} :=\Phi_{n-1}^{-1}(\bar u) \in S_{n-1}$. Since $n\ge p+t>p$, the right factor $h_t(\p{x}_p)$ does not involve $x_n$, and thus $ \Sc_{\bar{u}}h_t(\p{x}_p)=L_{n-1}(\Sc_{\tilde u}h_t(\p{x}_p))$ by Proposition~\ref{prop:schubert-lifting}, and the positive certificate of $\Sc_{\tilde u}h_t(\p{x}_p)$ can be passed to $ \Sc_{\bar{u}}h_t(\p{x}_p)$ as described in Section~\ref{sec:pass-lifting}. Therefore we can consider the new product $\Sc_{\tilde u}h_t(\p{x}_p)$ instead. We first check whether it reaches a stop, and if not, the two blocks of the permutation $\tilde{u}$ are still sorted decreasingly.  If $\tilde{u}(p)=1$, then it has a positive cut at \(p\), and we finish the normalization process. Otherwise, $\tilde{u}(n-1)=1$, and we perform another size reduction to $\tilde{u}$. We repeat this process until either a stop is reached or a positive cut at $p$ is obtained. Since each size reduction decreases the size by one, this process terminates after finitely many steps.

In general, the \emph{normalization} of a product $\Sc_wF$ with $w\in S_n$ consists of two steps: we first apply adjacent swaps to arrange the entries of $w$ in decreasing order within the symmetric blocks of $F$ and then successively perform size reductions until the last entry of the current permutation is not $1$, under the condition that before each size reduction the current right factor $F$ does not involve the greatest variable. This condition is checked using the size stop for the right factor. If a stop is reached at any stage, we terminate the process. Otherwise a new product $\Sc_{\bar{w}}F$ is constructed and the resulting permutation \(\bar w\) is said to be \emph{normalized} w.r.t. $F$.

{\bf Parent identity with a positive cut}. Assume now that $p$ is a positive cut for $\overline{u}$, and we can apply the parent identity \eqref{eq:parent} to reduce the problem of constructing the positive certificate of $\Sc_{\overline{u}}h_t(\p{x}_p)$ to that for its children, including the same-right one and the derivative ones. For the same-right one, we find that the length $\ell(\overline{u}s_p)$ increases by $1$ from $\ell(\overline{u})$; for the derivative ones, we know that the right factor becomes $\partial_ph_t(\p{x}_p) = h_{t-1}(\p{x}_{p+1})$, and thus the degree of the complete homogeneous polynomials decreases by $1$. We will use these parameters to define the integer measure for the Row case so that every inductive operation in the steps above will decrease this measure at least by $1$.

\begin{theorem}\label{thm:row}%
For all $a,m\ge1$, $N\ge m+a$ and $\pi\in S_N$, a finite construction gives a positive certificate for $\Sc_{\pi} s_{(m)}(\p{x}_a)$, with Schubert polynomials of lengths $\ell(\pi)+m$. %
\end{theorem}

\begin{proof}
At the beginning of the construction, take $u=\pi$, $n=N$, $p=a$, and $t=m$. In the induction we work with products of the form $\Sc_uh_t(\p{x}_p)$ with $u\in S_n$, and we use the integer $\mu=n+D_n-\ell(u)$ as the measure in the induction. More precisely, we use strong induction on $\mu$ simultaneously for all current Row parameters $p$ and $t$ and permutations $u\in S_n$. We allow the unit $t=0$ and for $t\ge1$ require $n\ge p+t-1$ for the first size stop. Since $\ell(u)\le D_n$, we have $\mu\ge n\ge1$. At the least possible measure $\mu=1$ we have $n=1$, and at this base case the product reaches a stop and thus the positive certificate can be constructed. 

Let $\Sc_uh_t(\p{x}_p)$ with $u\in S_n$ be the current product in the induction. We first check whether it reaches a stop or not: when $t=0$, the unit stop gives the certificate $\Sc_u$ with a zero ideal vector; when $\ell(u)+t>D_n$, use the degree stop and reduction modulo $\gbvec^{(n)}$ to construct the complete ideal vector; when the size stop $p+t=n+1$ happens, we have $h_t(\p{x}_p)=g_p^{(n)}$, so the certificate has empty Schubert sum and the only nonzero entry in the ideal vector is $A_p=\Sc_u$. 

Otherwise we have $t\ge1$ and $n\ge p+t$, and then normalize $\Sc_uh_t(\p{x}_{p})$ to have $\Sc_{\bar u}h_t(\p{x}_p)$ if no stop is reached in the process. In the process of normalization, there are two operations, adjacent swaps and size reductions, applied to the permutation. Note that each swap of an ascent in the permutation increases its length by one and therefore decreases $\mu$ by 1; for size reduction of $u \in S_n$ to $\Phi_{n-1}^{-1}(u)\in S_{n-1}$, we have $\ell(\Phi_{n-1}^{-1}(u)) = \ell(u) -(n-1)$ and $D_{n-1} = D_n - (n-1)$, so the measure $\mu$ drops by 1. We check the stops after each operation. If a stop is reached during this process, we construct the certificate at that stop, apply the operators already recorded as described in Sections~\ref{sec:pass-difference} and \ref{sec:pass-lifting}, and finish this branch.

Otherwise let $\bar{n}$ be the current size of $\bar u$. Now $\bar{u}$ has a positive cut at $p$. Set $v=\bar{u}s_p$, $F=h_t(\p{x}_p)$, and $G=\partial_pF=h_{t-1}(\p{x}_{p+1})$, and apply the parent identity~\eqref{eq:parent} to $\Sc_{\bar{u}}F$. For the same-right child $\Sc_vF$, check whether it reaches a degree stop. Otherwise it is still a valid Row product with $t+p \leq \bar{n}$ and we have $\ell(v)=\ell(\bar u)+1$, so the measure of $\Sc_vF$ decreases by $1$ and its positive certificate is dealt with by induction. Every derivative child $\Sc_wG$ has the right factor $G$, and we first check whether it reaches a unit stop when $t=1$ or a degree stop and construct the certificate if so. Otherwise it is still a valid Row product because for $G$ we have $(p+1)+(t-1)=p+t\le \bar{n}$. Note that the left Schubert polynomial $\Sc_w$ always has length $\ell(\bar u)+1$ whether $w=v$ for the adjacent child or $w\in\mathcal E_p(\bar u)$, and thus the measure for the derivative children decreases by $1$: their positive certificates are also dealt with by induction. After the positive certificates of all the children are constructed, we combine them to obtain that for $\Sc_{\bar u}F$ by the construction following the discussions below Proposition~\ref{prop:parent}.

By induction we have proved that the positive certificate of $\Sc_{\pi}s_m(\p{x}_a)$ can be constructed in a finite number of steps. Now let us study the degrees of Schubert polynomials in the certificate. We will prove that the degrees of our products after applying the operators ahead of them are invariant throughout the induction, and this implies that the degrees of Schubert polynomials in the certificate are all equal to the degree  $\ell(\pi)+m$ of the initial product $\Sc_{\pi}s_{m}(\p{x}_a)$, for the only way to derive a Schubert polynomial in the Schubert sum of the positive certificate is by reaching a unit stop, where the degree of the Schubert polynomial is also equal to that of the corresponding product. 

Note that the operator of divided difference applied to a Schubert polynomial, when it does not produce a zero polynomial, decreases its length and thus the degree by 1. The size reduction from $u \in S_n$ with $1$ at its tail to $\Phi_{n-1}^{-1}(u)\in S_{n-1}$ decreases its length by $n-1$. The lifting $L_{n-1}:P_{n-1}\rightarrow P_n$ multiplies the input polynomial by $x_1\cdots x_{n-1}$ and thus increases the degree by $n-1$. Then one can see that in the normalization process, the length increase by 1 due to each adjacent swap is compensated by the later corresponding divided difference to decrease the length by 1; the length decrease by $n-1$ due to the size reduction is compensated by the later lifting to increase the degree by $n-1$. In the parent identity, the degrees of all the child products after their respective returns equal the degree of the parent product $\Sc_{\bar u}F$: for the same-right one, we have a length increase by 1 due to the adjacent swap from $\bar{u}$ to $v$ followed by a divided difference to decrease the length by 1; for all the derivative ones $\Sc_w G$, the length increase by 1 from $\bar{u}$ to $w$ is compensated by the degree drop by $1$ from $F$ to $G$. To summarize, the degrees of our products  after applying the operators ahead of them in the whole induction are invariant and all equal to the initial value  $\ell(\pi)+m$. 
\end{proof}

\subsection{Illustrative example}
Consider the product $\Sc_{54132} h_1(\p{x}_3)$. The variables of $h_1(\p{x}_3)$ are $x_1,x_2,x_3$, and the permutation is already normalized as $541\mid32$, with a positive cut at $3$. Next we locate all the polynomials in the parent identity for $\Sc_{54132} h_1(\p{x}_3)$. The adjacent upward cover of $54132$ is $(3,4)$, giving $54312$, and the only other upward cover with nonzero coefficient in the parent identity is $(3,5)$, giving $54231$. Note that $\partial_3(h_1(\p{x}_3)) = h_0(\p{x}_4) = 1$, so the derivative children both reach the unit stop. The complete parent identity is therefore

\begin{equation*} %
 \Sc_{54132} h_1(\p{x}_3) =\partial_3(\Sc_{54312}h_1(\p{x}_3)) +\Sc_{54312}+\Sc_{54231}+J,
\end{equation*}
where
\[
 J=(x_3-x_4)\Sc_{54132}-2\Sc_{54312}-\Sc_{54231}
   =-x_1^4x_2^3(x_3^2+x_3x_4+x_4^2)\in I_5.
\]

Next let us deal with all the child products in the parent identity. The two derivative children are already Schubert polynomials and each supplies one occurrence in the Schubert sum for the positive certificate of $\Sc_{54132} h_1(\p{x}_3)$. For the same-right product $\Sc_{54312}h_1(\p{x}_3)$, clearly it does not reach a unit or size stop. One can also check that $\ell(54312)=9$ and thus $\deg(\Sc_{54312}h_1(\p{x}_3)) = \ell(54312) + 1 = 10 = D_5$: it does not reach a degree stop either. Then we normalize the permutation $54312$ to obtain $54321$, and $\Sc_{54312}h_1(\p{x}_3)=\partial_4(\Sc_{54321}h_1(\p{x}_3))$. The new product $\Sc_{54321}h_1(\p{x}_3)$ after normalization reaches the degree stop: $\deg(\Sc_{54321}h_1(\p{x}_3)) = \ell(54321) + 1 = 11 > D_5$. As a polynomial in $I_5$, its positive certificate only involves the ideal vector, which can be constructed by reduction w.r.t. the Gr\"{o}bner basis $\p{g}^{(5)}$. 

The final positive certificate of $\Sc_{54132} h_1(\p{x}_3)$ is 
\begin{equation*}
 \Sc_{54132}h_1(\p{x}_3) =\Sc_{54312}+\Sc_{54231}+\Avec\cdot\p{g}^{(5)}, \mbox{ with } \Avec =(-x_1h_2(\p{x}_2)(x_3+x_4),\,x_1^4(x_3+x_4),\,0,0,0).
\end{equation*}

\section{Hook: two-row hook Schur polynomial}\label{sec:hook}
For the hook Schur polynomial $s_{(m,1)}(\p{x}_a)$, we can expand it and its derivative using the Jacobi--Trudi identity as follows:
\begin{align*}
 J_0 :=s_{(m,1)}(\p{x}_a)
   &=h_1(\p{x}_{a-1})h_m(\p{x}_a)-h_{m+1}(\p{x}_{a-1}),\\
 J_1 :=\partial_aJ_0&=h_1(\p{x}_{a-1})h_{m-1}(\p{x}_{a+1}).
\end{align*}
Note that though a negative coefficient appears in the Jacobi--Trudi expansion of $J_0$, we do not explicitly use this expansion in our reduction: this explicit expression is only for theoretical analysis of its properties such as the validity condition, size stop, and position of the nonzero derivative. 

As one will see from the parent identity applied to a product with the right factor $J_0$, its derivative children with the right factor $J_1$ are essentially products of Schubert polynomials with two one-row Schur polynomials, whose positive certificates can be constructed using Theorem~\ref{thm:row} and \eqref{eq:two-rows}. As a result, we only need to deal with the same-right child in the induction, which means that we only need to consider the product in the form of $\Sc_uJ_0$ with $u\in S_n$ in the induction. %

{\bf Size stop}. For the product $\Sc_uJ_0$ with $u\in S_n$, the condition for the size stop is that the required size $m+a = (m+1)+(a-1)$ for $J_0$ is equal to $n+1$ for $u \in S_n$. Then
$$J_0 =h_1(\p{x}_{a-1})h_m(\p{x}_a)-h_{m+1}(\p{x}_{a-1}) = h_1(\p{x}_{a-1})g_a^{(n)} - g_{a-1}^{(n)},$$
and thus the positive certificate for $\Sc_uJ_0$ reaching the size stop is $\Sc_uJ_0 = \Sc_uh_1(\p{x}_{a-1})g_{a}^{(n)}-\Sc_ug_{a-1}^{(n)}$, which does not involve the Schubert sum.

{\bf Normalization}. Normalization of $\Sc_uJ_0$ is the same as in the Row case. 

{\bf Parent identity}. For a product $\Sc_uJ_0$ with $u\in S_n$, assume that it does not reach a stop. Then $n \geq m+a$. Similarly $J_0$ is symmetric in the variables $x_1, \ldots, x_a$ and $x_{a+1}, \ldots, x_n$ respectively. Without loss of generality, assume that $u$ is normalized w.r.t. $J_0$ to have a positive cut at $a$ and let $v=us_a$. Then the parent identity gives us 
\begin{equation*}%
 \Sc_uJ_0=\partial_a(\Sc_vJ_0)
       +\Sc_vJ_1+\sum_{w\in{\mathcal E_a(u}}\Sc_wJ_1+J_{u,a}J_1.
     \end{equation*}

     Note that for each child product, the size stays the same as $n$ and the required size of $J_0$ is $m+a$. The first factor of $J_1$ has required size $a$, and the second has required size $m+a$ when $m>1$ and is a unit when $m=1$. Each derivative child is a product in the form $\Sc_wJ_1 = \Sc_wh_1(\p{x}_{a-1})h_{m-1}(\p{x}_{a+1})$. Here $\Sc_wh_1(\p{x}_{a-1})$ is a valid product for the Row case whose positive certificate can be constructed with Theorem~\ref{thm:row}. The Schubert polynomials in the positive certificate of $\Sc_wh_1(\p{x}_{a-1})$ still have size $n$, and thus for $m>1$ their products with $h_{m-1}(\p{x}_{a+1})$ are still valid for the Row case. For $m=1$, simply remove the unit second factor. Following \eqref{eq:two-rows} we can construct the positive certificate of each derivative child in the form $\Sc_wJ_1$ in the parent identity. The same-right child is still a valid product for the Hook case and is handled by induction, for the length of the corresponding permutation increases by 1. 

\begin{theorem}\label{thm:hook}%
For every $a\ge4,m\ge1,N\ge m+a$ and $\pi\in S_N$, a finite construction gives the positive certificate of $\Sc_{\pi}s_{(m,1)}(\p{x}_a)$, with Schubert polynomials all of length $\ell(\pi)+m+1$. %
\end{theorem}
\begin{proof}
For the initial Hook product, take $u=\pi$ and $n=N$.
  As discussed above, in the induction we only need to deal with products in the form of $\Sc_uJ_0$ with $u\in S_n$, and we use the same integer measure as in the Row case. The strong induction on $\mu=n+D_n-\ell(u)$ is for all $u\in S_n$ and $n\ge a+m-1$. Its least possible value is $a+m-1$, at which the product reaches a stop.

  Let $\Sc_uJ_0$ be the current product. We first check its stops: the unit stop will not be reached unless we call the proven Row case; if $\ell(u)+m+1>D_n$, use the degree stop to obtain the complete ideal vector; at $n=m+a-1$, the size stop gives a positive certificate with an empty Schubert sum and ideal vector entries $A_{a-1}=-\Sc_u$ and $A_a=\Sc_u h_1(\p{x}_{a-1})$, with all the other entries equal to zero. 

  For a product $\Sc_uJ_0$ which does not reach a stop, we have $n\ge m+a$. Normalize with the same stop checks and measure decreases as in Row. Before each size reduction the right factor does not involve the greatest variable. If a stop is reached in the normalization process, return its positive certificate with the recorded operators and finish this branch. Otherwise assume that the size becomes $\bar{n}$ and $\bar{n}\geq m+a$, and let the normalized permutation be $\bar{u}$ and $v=\bar{u}s_a$. Then the arguments for applying normalization and the parent identity are the same as those in the proof for the Row case, except that now the form of the derivative children in the parent identity is
\[
 \Sc_wJ_1=\Sc_w h_1(\p{x}_{a-1})h_{m-1}(\p{x}_{a+1}),
 \qquad w\in\{v\}\cup \mathcal E_a(\bar u).
\]

For the first product $\Sc_w h_1(\p{x}_{a-1})$ on the right-hand side, we have $w\in S_{\bar n}$ and $1+(a-1)=a \leq \bar{n}$, and thus it is a valid product for the proved Row case. Use Theorem~\ref{thm:row} to construct the certificate of $\Sc_w h_1(\p{x}_{a-1})$, and we know that the size of each Schubert polynomial in its Schubert sum is still $\bar n$. When $m>1$, for the second product of the Schubert polynomial in the sum multiplied by $h_{m-1}(\p{x}_{a+1})$, the required size of $h_{m-1}(\p{x}_{a+1})$ is $(m-1)+(a+1) = m+a \leq \bar n$, and thus the second product is still a valid one for the Row case. In this case, after constructing the certificates for all the Schubert polynomials multiplied with $h_{m-1}(\p{x}_{a+1})$ in the Schubert sum of the first certificate, the final certificate for $\Sc_wJ_1$ can be constructed as presented in Section~\ref{sec:pass-multiplication}. When $m=1$, the factor $h_{m-1}(\p{x}_{a+1})$ becomes $1$ and the second Row case can be omitted. The same-right child $\Sc_{v}J_0$ has a smaller measure, and thus after the stop checks use the induction hypothesis to construct the certificate for this child.

After all the positive certificates of the children are constructed, we assemble all of them, including the ideal vector of $J_{\bar u,a}J_1$, following Proposition~\ref{prop:parent}, and return the certificate by the recorded normalization operators. The induction is finite, since every same-layer operation decreases the measure and Row terminates independently. 
The proof of the degree  $\ell(\pi)+m+1$ of the Schubert polynomials of the positive certificate of $\Sc_{\pi}s_{(m,1)}(\p{x}_a)$ is similar to that in the Row case. 
\end{proof}

\section{\texorpdfstring{Root$_2$}{Root 2}: the base for general two-row Schur polynomial}\label{sec:root2}
Compared with the Row and Hook cases proved above, taking derivatives in the Root$_2$ case becomes more complicated. For the Schur polynomial $s_{(m,2)}(\p{x}_a)$ with $m \geq 2$ and $a \geq 3$, write $H_0 = s_{(m,2)}(\p{x}_a)$. Then it and its only non-zero derivative $H_1 := \partial_a H_0$ can be written as follows by using the Jacobi--Trudi identity
\begin{align}
 H_0=s_{(m,2)}(\p{x}_a) &= h_2(\p{x}_{a-1}) h_m(\p{x}_a)-h_1(\p{x}_a) h_{m+1}(\p{x}_{a-1}),\notag\\
 H_1=\partial_a H_0 &= h_2(\p{x}_{a-1}) h_{m-1}(\p{x}_{a+1})-h_{m+1}(\p{x}_{a-1}).\notag
\end{align}

Note that $H_1$ above involves three complete homogeneous polynomials in two blocks of variables: $x_1, \ldots, x_{a-1}$ and $x_1, \ldots, x_{a+1}$, and thus $H_1$, unlike $H_0$, is symmetric in three blocks of variables instead: $\{x_1, \ldots, x_{a-1}\}$, $\{x_a, x_{a+1}\}$, and $\{x_{a+2}, \ldots, x_{n}\}$. Then the two nonzero derivatives of $H_1$ we will use in the induction are
\begin{align}
 H_{2, l} &:=\partial_{a-1}H_1 =h_1(\p{x}_a) h_{m-1}(\p{x}_{a+1})-h_m(\p{x}_a) =s_{(m-1,1)}(\p{x}_{a+1}),\notag \\
  H_{2,r} &:= \partial_{a+1}H_1 = h_2(\p{x}_{a-1}) h_{m-2}(\p{x}_{a+2}). 
\end{align}
Here $H_{2, l}$ and $H_{2, r}$ are the derivatives of $H_1$ w.r.t. $\partial_{a-1}$ and $\partial_{a+1}$ respectively and products of a Schubert polynomial with them are reduced to the known cases of Hook and multiplication by two one-row Schur polynomials.

As a result, with reduction by normalization and the parent identity, we only need to deal with products of the form $\Sc_{u}F$ with $F=H_0$ or $H_1$ in the induction. 

{\bf Size stop}. Let $\Sc_u$ be a Schubert polynomial with $u\in S_n$. Then for the products $\Sc_uH_0$ and $\Sc_uH_1$, the common condition for the size stop is $m+a = (m+1)+(a-1)=(m-1)+(a+1)= n+1$. Under this condition, the polynomials become
\begin{equation*}
 H_0 = h_2(\p{x}_{a-1}) g_a^{(n)}-h_1(\p{x}_a) g_{a-1}^{(n)}, \qquad H_1 = h_2(\p{x}_{a-1}) g_{a+1}^{(n)}- g_{a-1}^{(n)},
\end{equation*}
and thus the positive certificates of $\Sc_uH_0$ and $\Sc_uH_1$ can be constructed accordingly. 

{\bf Normalization}. The normalization process for $\Sc_uH_0$ is the same as in the Row case, but that for $\Sc_uH_1$ is different, for $H_1$ is symmetric in three blocks of variables: 
\[
\underbrace{1,\ldots,a-1}_{\text{head}}
 \ \big|\ \underbrace{a,a+1}_{\text{middle}}
 \ \big|\ \underbrace{a+2,\ldots,n}_{\text{tail}}.
\]
As a result, adjacent swaps inside each block are allowed to sort $u$ to $\overline{u}$ with decreasing values in each block. Then $1$ can end up at the end of the head, middle, or tail block. When $1$ is the tail of $\overline{u}$, then we apply successive size reduction until $1$ is not the tail in the new permutation or a stop is reached. Otherwise, when $1$ is the tail of the head or middle block, we need to prove that $\overline{u}$ has a positive cut at $a-1$ or $a+1$ respectively to apply the parent identity.

By Proposition~\ref{prop:size-reduction}, legal size reductions preserve the comparisons between the retained entries of a permutation and all annihilation positions that remain valid in the smaller size, as long as a size stop is not reached. Therefore, in all our following proofs for a normalized permutation, it suffices to consider the adjacent swaps in the normalization process, omitting the subsequent size reductions.

\begin{proposition}\label{prop:norm-3}
  Let $\Sc_uH_1$ with $u\in S_n$ and $n\ge a+m$ be a continuing product in the inductive proof such that $u = (\mathcal H_\downarrow\mid M>z\mid \mathcal T_\downarrow)$ is normalized w.r.t. the three blocks of $H_1$. Then either $z=1$ or $M> \max \mathcal T$. 
\end{proposition}

\begin{proof}
  The first appearance of a product with the right factor $H_1$ in the inductive proof comes from a derivative child of the parent identity applied to a parent product  $\Sc_vH_0$. Then $v$ has a positive cut at $a$, and thus $v = (\mathcal A_\downarrow,1\mid t, \mathcal T_\downarrow)$ with $t > \max \mathcal T$. There are three cases in total for the derivative children in the parent identity. %

  (1. Adjacent cover) The new permutation is obtained from $v$ by swapping $1$ and $t$, and thus sorting it w.r.t. the three blocks gives $(\mathcal A_\downarrow, \mid t, 1\mid \mathcal T_\downarrow)$: now $z=1$ and $M=t>\max \mathcal T$. 

  (2. End cover) Let the selected tail value be $v(b)=r<t$. Swapping positions $a,b$ gives the middle block $(r,t)$ and sorting w.r.t. the three blocks gives $(\mathcal A_\downarrow, \mid t, r \mid \mathcal T'_\downarrow)$, where $\mathcal T'$ is the new tail block obtained by replacing $r$ with $1$ in $\mathcal T$. Clearly we have $M = t > \max \mathcal T'$. 

  (3. Front cover) Let $s<t$ be the selected head value. Then the new middle block becomes $(1,s)$, and sorting gives a middle block $(s, 1)$. Clearly $z=1$ holds now.

  The statement is proved for the first appearance of a product with the right factor $H_1$ from $H_0$. The other appearances in the induction come from the following three situations: as the right-same child of a parent identity for a positive cut at $a-1$, as that for a positive cut at $a+1$, and as a smaller-size new product constructed by removing $1$ at the tail of a permutation. Assume now that for a product $\Sc_vH_1$ with $v = (\mathcal H_\downarrow\mid M>z\mid \mathcal T_\downarrow)$, we have $z=1$ or $M> \max \mathcal T$. Next we prove the statement for the three situations stated above to generate a new product  $\Sc_uH_1$. We use $M'$ and $z'$ with $M' > z'$ to denote the corresponding values in the middle block of the new permutation $u$, after sorting in decreasing order. 

  (1) When 1 is the tail of $\mathcal H$, write $\mathcal H = (\tilde{\mathcal H}, 1)$. Then $v = (\tilde{\mathcal H}_\downarrow, 1\mid M>z\mid \mathcal T_\downarrow)$. Now $z \neq 1$ and thus $M > z$ and $M > \max \mathcal T$, so $v$ has a positive cut at $a-1$. The parent identity for $\Sc_vH_1$ produces the right-same child $\Sc_{u}H_1$ with the permutation $u=vs_{a-1} = (\tilde{\mathcal H}_\downarrow, M\mid 1, z\mid \mathcal T_\downarrow)$. The sorting produces the middle block $(z, 1)$, and thus the condition $z'=1$ holds.

  (2) When 1 is the tail of the middle block, namely $z=1$, write $\mathcal T = (t, \tilde{\mathcal T})$. Then $v = (\mathcal H_\downarrow\mid M>1\mid t, \tilde{\mathcal T}_\downarrow)$ and $v$ has a positive cut at $a+1$. The parent identity for $\Sc_vH_1$ produces the right-same child $\Sc_{u}H_1$, with the permutation $u=vs_{a+1} = (\mathcal H_\downarrow\mid M, t\mid 1, \tilde{\mathcal T}_\downarrow)$. Let $\mathcal T'$ be the new tail block sorted from $(1, \tilde{\mathcal T}_\downarrow)$ decreasingly. Then $M'=\max(M,t)\ge t>\max\mathcal T'$, for all the entries of $\tilde{\mathcal T}$ and $1$ are smaller than $t$.

(3) When $1$ is at the end of the tail block, the hypothesis gives $M>\max\mathcal T$. Every legal size reduction preserves this strict comparison with the retained tail as explained above, unless a stop is reached. %
\end{proof}

Proposition~\ref{prop:norm-3} guarantees that normalization of $u$ w.r.t. the three blocks of $H_1$ of a product $\Sc_uH_1$ in the induction always leads to a permutation with a positive cut at either $a-1$ or $a+1$ if $1$ does not become the tail: when the condition $z=1$ holds, clearly we have a positive cut at $a+1$; otherwise $1$ is at the tail of the head block and the condition $M> \max \mathcal T$ guarantees that we have a positive cut at $a-1$. With this property, we are ready to construct the positive certificate for the $\Root_2$ case. 

\begin{theorem}[The two-box case $\Root_2$]\label{thm:base-root}
For every $a\ge3$, $m\ge2$, $N\ge a+m$ and $\pi\in S_N$, a finite construction gives a positive certificate for $\Sc_{\pi}s_{(m,2)}(\p{x}_a)$, and all the Schubert polynomials in its Schubert sum have length $\ell(\pi)+m+2$.

Moreover, for every $\pi\in S_N$ whose three blocks are sorted decreasingly w.r.t.\ $H_1$ with the middle block $(M>z)$ and tail block $\mathcal T$ such that $M>\max\mathcal T$, a finite independent construction gives a positive certificate for $\Sc_{\pi}H_1$ with Schubert polynomials of length $\ell(\pi)+m+1$.
\end{theorem}

\begin{proof}
For either initial product in the theorem, take $u=\pi$ and $n=N$. As explained above, the current right factor in the induction is either $H_0$ or $H_1$, for products with right factors $H_{2,l}$ and $H_{2,r}$ are received by the Hook and Row cases respectively. We use the same integer measure as in the Row and Hook cases. In this induction we consider how to construct the positive certificates for two kinds of products $\Sc_uH_0$ and $\Sc_uH_1$ with $u\in S_n$ and $a+m-1\le n\le N$, by simultaneous strong induction on $\mu=n+D_n-\ell(u)$ for fixed $a,m$. The left permutation for $H_0$ is arbitrary. For a continuing $\Sc_uH_1$ we assume $u$ has its three blocks sorted decreasingly (possibly ending in $1$) as $u =(\mathcal H_\downarrow\mid M>z\mid\mathcal T_\downarrow)$ such that $z=1$ or $M>\max\mathcal T$, as proved in Proposition~\ref{prop:norm-3}. The independent $H_1$ input of the theorem satisfies the latter comparison at its own start. At the least possible measure $a+m-1$, the product reaches a size stop. Each normalization step decreases $\mu$ by one as in the Row case.

We first check the stops. The unit stop will not be reached unless we call the proven Row case. When the product reaches the degree stop with $\ell(u)+m+2 > D_n$ for $\Sc_uH_0$ and $\ell(u)+m+1 > D_n$ for $\Sc_uH_1$, the full ideal vector will be constructed by reduction modulo $\gbvec^{(n)}$. The common size stop for the two kinds of products is $n=a+m-1$. Under this condition, for $\Sc_uH_0$ the possibly nonzero entries in the ideal vector are $A_{a-1}=-\Sc_u h_1(\p{x}_a)$ and $A_a=\Sc_u h_2(\p{x}_{a-1})$, while those for $\Sc_uH_1$ are $A_{a-1}=-\Sc_u$ and $A_{a+1}=\Sc_u h_2(\p{x}_{a-1})$. In these stop cases the Schubert sum is empty.

Otherwise $n\ge a+m$. First consider the product $\Sc_uH_0$, and normalize it as in the Row case. If a stop is reached, return its certificate using the recorded operators. Otherwise apply the parent identity at $a$ at the resulting size. The same-right child and every derivative child have smaller measure before normalization, since each cover increases the length by one. If no stop is reached, each derivative child after normalization satisfies the conditions in Proposition~\ref{prop:norm-3}, and the simultaneous induction applies to the continuing children.

Next consider the product $\Sc_uH_1$ with $u =(\mathcal H_\downarrow\mid M>z\mid\mathcal T_\downarrow)$ such that $z=1$ or $M>\max\mathcal T$. If $1$ is the tail of $u$, then apply successive size reduction, say $t$ times, to $u$ to obtain $\bar{u}$ until a stop is reached or the tail of $\bar u$ is no longer $1$, and consider instead the new product $\Sc_{\bar{u}} H_1$ with the relative return $L_{n-t}^n$. Now the measure for the new product decreases by $t$. Use the certificate at the stop, or the induction hypothesis when it continues, and pass the full certificate through $L_{n-t}^n$. This finishes the tail case. When $1$ is not the tail of $u$, then $u$ has a positive cut at $a-1$ when $1$ is in the head block, and at $a+1$ when $1$ is in the middle one.

When $u$ has a positive cut at $a-1$, apply the parent identity to $\Sc_uH_1$ at $a-1$. Then the same-right child $\Sc_{us_{a-1}}H_1$ has measure decreased by one, and after checking the stops, by Proposition~\ref{prop:norm-3} $us_{a-1}$ will be normalized to satisfy the conditions for products with the right factor $H_1$ and thus the positive certificate of $\Sc_{us_{a-1}}H_1$ is dealt with by induction. Each derivative child is of the form $\Sc_wH_{2,l}$ and the right factor $H_{2, l} =s_{(m-1,1)}(\p{x}_{a+1})$ is a two-row hook Schur polynomial. Note that for $H_{2, l}$ we have $(m-1)+(a+1) = m+a \leq n$, and thus the product $\Sc_wH_{2,l}$ is a valid input for Theorem~\ref{thm:hook} and thus received by the Hook case. When $u$ has a positive cut at $a+1$, the arguments are similar, except that now the derivative children are in the form $\Sc_wH_{2,r} = \Sc_w\partial_{a+1}H_1 = \Sc_wh_2(\p{x}_{a-1}) h_{m-2}(\p{x}_{a+2})$ with $2+(a-1)\le n$ and $(m-2)+(a+2)\le n$, and thus their positive certificates are received by multiplication of two Row cases as presented in Section~\ref{sec:pass-multiplication}. In particular, when $m=2$, remove the unit second factor and use only the first Row construction.

In each cut case the remaining same-right child is handled by the induction hypothesis after the stop checks and normalization. All continuing derivative children are handled by the stated independent constructions at the current size. For each parent identity, the certificates of all the children are constructed and combined according to Proposition~\ref{prop:parent}. Pass this entire parent certificate through the actual return operator.

Now every product which does not reach a stop has been reduced to a Root$_2$ product with a strictly smaller measure or to an independent Row or Hook case. For the former the positive certificate is constructed by induction and for the latter by the corresponding theorems, and the construction therefore terminates. For the lengths of the Schubert polynomials in the positive certificates, the degrees of all the products in the induction can also be proved to be invariant as in the proof for the Row case. Therefore the lengths of the Schubert polynomials are all equal to the degree of the initial product, namely $\ell(\pi)+m+2$ for the initial $H_0$ input and $\ell(\pi)+m+1$ for the independent $H_1$ input.
\end{proof}

\section{General two-row Schur polynomial: the same layer}\label{sec:same}
In this section and those to follow, we write $d=a-1$ and $c_k=a+k$. Fix $a\ge3$ and $m\ge r\ge3$. Consider the product of an arbitrary Schubert polynomial with the right factor $H_0 :=s_{(m,r)}(\p{x}_a)$. The parent identity will produce new products of Schubert polynomials with derivatives of $H_0$. Using the recurrence~\eqref{eq:hrec}, the Jacobi--Trudi expression for $H_0$ is
$$H_0 = h_r(\p{x}_{a-1})h_m(\p{x}_a)-h_{r-1}(\p{x}_a)h_{m+1}(\p{x}_{a-1}).$$
For $j=1, \ldots, r$, let $H_j=\partial_{a+j-1}\cdots\partial_aH_0$. Then the only possible nonzero derivatives of $H_j$ are at $d$ and $a+j$, and the Jacobi--Trudi identity gives $$ H_j =h_r(\p{x}_{a-1})h_{m-j}(\p{x}_{a+j})-h_{r-1-j}(\p{x}_{a+j})h_{m+1}(\p{x}_{a-1}).$$
In particular, $H_r=h_r(\p{x}_{a-1})h_{m-r}(\p{x}_{a+r})$ and multiplication with it is reduced to two Row cases. 

It is clear that $\deg H_j=m+r-j$ and for $1\le j<r$, the symmetry blocks of $H_j$ are
$$\underbrace{1,\ldots,a-1}_{\text{head}}
 \ \big|\ \underbrace{a,\ldots, a+j}_{\text{middle}}
 \ \big|\ \underbrace{a+j+1,\ldots,n}_{\text{tail}}.$$
 Note that the length of the head blocks is the same for all $H_j$, but those for the middle and tail blocks depend on $j$. In particular, the length of the middle block is $j+1$, and throughout this section, we use $l:=j+1$ for the middle length. 

 We may also take the derivative of $H_j$ at $d$, and set $B_j=\partial_dH_j$ for $j=1, \ldots, r-1$. Then for $B_j$ the Jacobi--Trudi identity gives
 $$B_j =h_{r-1}(\p{x}_a)h_{m-j}(\p{x}_{a+j})       -h_{r-1-j}(\p{x}_{a+j})h_m(\p{x}_a).$$
 Furthermore, we also have the relationship $B_{k+1}=\partial_{c_k}B_k$ for any $k=1, \ldots, r-2$. Recall that we have $B_k = \partial_d H_k$ and $H_{k+1} = \partial_{c_k}H_k$. With $k\geq 1$, we know that the distance between $\partial_d$ and $\partial_{c_k}$ is $c_k - d = (a+k)-(a-1)=k+1 \geq 2$, and thus 
 $$\partial_{c_k}B_k = \partial_{c_k}(\partial_d H_k) = \partial_d(\partial_{c_k} H_k) = \partial_dH_{k+1} = B_{k+1}.$$
 
 In particular, we have $B_1=s_{(m-1,r-1)}(\p{x}_{a+1})$, which is a Schur polynomial in $\tilde{a}:=a+1$ variables with smaller numbers of boxes $\tilde{m}:=m-1$ and $\tilde{r}:=r-1$ in the two rows. We regard multiplication by $B_1$ with parameters $\tilde{a}$, $\tilde{m}$, and $\tilde{r}$ as a problem \emph{on a lower layer} in the induction. In this problem on a lower layer, write $\tilde{H}_0=B_1$ and $\tilde{H}_j = \partial_{\tilde{a}+j-1}\cdots\partial_{\tilde{a}}\tilde H_0$ for $j=1, \ldots, \tilde{r}$. Then one can check
\[
B_j =\partial_{a+j-1}\cdots\partial_{a+1}B_1 = \partial_{\tilde{a}+j-2}\cdots\partial_{\tilde{a}}\tilde{H}_0 = \tilde{H}_{j-1}
\]
for $j=1, \ldots, r-1$. This means that taking the derivative of $H_j$ at $d$ gives $B_j=\tilde{H}_{j-1}$, and multiplication of a Schubert polynomial with $B_j$ becomes a problem on a lower layer in the induction.

Compared with multiplication of a Schubert polynomial with $B_j$, that with $H_j$ is called a problem \emph{on the same layer}. In this section we deal with the same layer, and the remaining part of this section is devoted to proving the properties of these kinds of products, together with their return operators, in Theorem~\ref{thm:rootr-same-layer}.  

In our general inductive proof for the Root$_r$ case, we need to trace the generated products and how they contribute to the certificate of the original product $\Sc_{\pi}H_0 \in P_N$ with the return operator. For each product $\Sc_uF$ with $u\in S_n$ arising in the recursion, we associate a \emph{return operator} $\C:P_n\to P_N$, which is a composite of divided differences and size-lifting operators accumulated along the recursion. The contribution of this product to the initial product is given by $\C(\Sc_uF)$.

The return operator of the initial product $\Sc_{\pi}H_0$ is the identity. If a new product is obtained from the current product through an identity with a relative return operator $\mathcal R$, then the return operator of the new product is $\C \mathcal R$. Suppose that $\C:P_n\to P_N$ is the return operator of the
current product $\Sc_uF$. The return operator is updated according to the following rules.
\begin{enumerate}
    \item[(1)] For an adjacent ascent swap $s_i$ in normalization,
    the return operator becomes $\C\partial_i$.

    \item[(2)] For a size reduction from $n$ to $n-1$,
    the return operator becomes $\C L_{n-1}$.

    \item[(3)] For the same-right child in the parent identity
    at a positive cut $i$, the return operator becomes
    $\C\partial_i$.

    \item[(4)] For each derivative child in the parent identity,
    the return operator remains $\C$.

\end{enumerate}

Next we present the main theorem in this section for the properties of the products generated in the same layer, and its proof is given after several preparatory propositions. They deal with the first appearance of this kind of product (Proposition~\ref{lem:first-entry}), the same-right child in the parent identity (Proposition~\ref{prop:rootr-same-right}), and the derivative children (Proposition~\ref{prop:rootr-derivative}), respectively. 

\begin{theorem}\label{thm:rootr-same-layer}
Assume $n\ge a+m$ and $1\leq j < r$ and let $\Sc_uH_j$ with $u\in S_n$ be a product in the inductive proof with the return operator $\C:P_n\to P_N$ such that $u = (\mathcal H_\downarrow\mid p_1>\cdots>p_{j+1}\mid \mathcal T_\downarrow)$ is normalized w.r.t. $H_j$. Let $q=\#\{i:p_i> \max\mathcal T\}$. Then the following statements hold:
  \begin{enumerate}
\item[(1)] $p_{j+1}=1$ or $p_1> \max \mathcal T $.
\item[(2)] $\C$ has annihilation positions at $c_q, \ldots, c_{j-1}$.
    \end{enumerate}
  \end{theorem}
  The number $q$ in the theorem is called the \emph{dominant number} for a normalized permutation $u$, and it counts the number of values in the middle block of $u$ which are larger than all those in the tail block. Before we give the proof of the theorem, let us first exploit what the properties therein provide. Condition~(1) is a generalization of the one we proved in Proposition~\ref{prop:norm-3}, and it guarantees that a positive cut can always be found in the permutation. Condition~(2) is new in the Root$_r$ case and actually poses a strong requirement on the return operator to go with the product, and the main purpose of this condition is to deal with products with $B_j$ on a lower layer in Section~\ref{sec:lower}.

\begin{proposition}\label{lem:first-entry}
Let $\Sc_uH_0$ be a product with $u\in S_n$~($n\ge a+m$) normalized w.r.t. $H_0$ with the return operator $\C:P_n\to P_N$. For each derivative child $\Sc_w H_1$ of $\Sc_uH_0$, assume that it does not reach a stop and its normalization gives $\Sc_{\bar{w}}H_1$ with the return operator $\C_{\bar{w}}$. Then $\bar{w}$ and $\C_{\bar{w}}$ satisfy conditions~(1) and (2) in Theorem~\ref{thm:rootr-same-layer}.
\end{proposition}

\begin{proof}
  Write $u = (\mathcal A_\downarrow,1\mid t,\mathcal T_\downarrow)$ which has a positive cut at $a$, and then $t > \max \mathcal T$. Then a derivative child $\Sc_w H_1$ can come from the following three cases and we study the three blocks corresponding to $H_1$:
  (1. Adjacent cover) The middle block of $w$ becomes $(t,1)$, which is already decreasing. Clearly now the dominant number $\bar q$ for $\bar w$ is at least $1$ and thus condition~(2) holds trivially. (2. End cover) Assume that $1$ is swapped with $v\in \mathcal T$. Then the middle block of $w$ becomes $(v,t)$, which is sorted to $(t,v)$, and now $t$ is larger than any element in the new tail block, so condition~(1) holds for $\bar{w}$. Furthermore, with $t$ in the middle block of $\bar{w}$ we know that the dominant number $\bar{q} \geq 1$, and thus condition~(2) holds trivially too.

  (3. Front cover) Assume $v\in\mathcal A$ is swapped with $t$. Then the middle block of $w$ is $(1, v)$, which is normalized to $(v, 1)$. If $\bar q\ge1$, condition~(2) is empty; if $\bar q=0$, condition~(2) requires that $\C_{\bar{w}}$ has an annihilation position at $a$. Let $\C_w$ be the return operator for $\Sc_w H_1$; then $\C_{\bar{w}}$ is obtained from $\C_w$ by adding divided differences inside three blocks, including $\partial_a$ for the middle one. By Proposition~\ref{prop:block-commutation} we can write $\C_{\bar{w}} = \C_w A \partial_a$, where $A$ is a certain composite of all the divided differences except $\partial_a$. Now we have $\C_{\bar{w}} \partial_a = \C_w A \partial_a^2 =0$, and condition~(2) is proved for $\C_{\bar{w}}$. 
\end{proof}

We have proved the base case for Theorem~\ref{thm:rootr-same-layer}: the first appearance of a product with the right factor $H_1$ from $H_0$ is when it is the derivative child of a product $\Sc_uH_0$. Next we prove that if a normalized product $\Sc_uH_j~(1\le j<r)$, together with its return operator, satisfies conditions~(1) and (2) of the theorem, then its same-right child in the parent identity, after normalization, also does. 

\begin{proposition}\label{prop:rootr-same-right}
Assume $n\ge a+m$ and $1\leq j < r$ and let $\Sc_uH_j$ be a product with the return operator $\C:P_n \rightarrow P_N$ such that $u\in S_n$ is normalized w.r.t. $H_j$ and $u$ and $\C$ satisfy conditions~(1) and (2) of Theorem~\ref{thm:rootr-same-layer}. For its same-right child $\Sc_v H_j$, assume that it does not reach a stop and its normalization gives $\Sc_{\bar{v}}H_j$ with the return operator $\C_{\bar{v}}$. Then $\bar{v}$ and $\C_{\bar{v}}$ satisfy conditions~(1) and (2) too.
\end{proposition}

\begin{proof}
Assume that $u = (\mathcal H_\downarrow\mid p_1>\cdots>p_{j+1}\mid \mathcal T_\downarrow)$ with $t = \max\mathcal T$ and the dominant number for $u$ is $q$. Consider the two cases for the position of $1$ in $u$. 

(1) If $1$ is the tail of $\mathcal H$, then $p_1>\max \mathcal T$ in condition~(1) guarantees that $u$ has a positive cut at $d$. Now $v = us_d$ and the middle block of $v$ becomes $(1, p_2, \ldots, p_{j+1})$, which is normalized to $(p_2 > \cdots > p_{j+1} > 1)$. Therefore condition~(1) holds for $\bar{v}$ and the dominant number for $\bar{v}$ is $\bar{q}=q-1$. Note that to normalize $v$ to $\bar{v}$, we apply divided differences in the middle block and then the head block. Let $C_{\mathcal H}$ be the composite of divided differences in the head block. Then
$$\C_{\bar{v}} = \C\partial_d  (\partial_{c_0}\cdots\partial_{c_{j-1}})\mathcal C_{\mathcal H}=\C\mathsf \A_{d, c_{j-1}}\mathcal C_{\mathcal H},$$
where $\A_{d, c_{j-1}}$ is as defined in Proposition~\ref{prop:consecutive-dd}.

Note that condition~(2) requires us to prove that $\C_{\bar{v}}\partial_{c_k} = 0$ for $k=\bar{q}, \ldots, j-1$. For $k=\bar{q}, \ldots, j-2$, by Proposition~\ref{prop:consecutive-dd} we have $\A_{d, c_{j-1}}\partial_{c_k} = \partial_{c_{k+1}}\A_{d, c_{j-1}}$, and thus
$$\C_{\bar{v}}\partial_{c_k} = \C\A_{d, c_{j-1}}\mathcal C_{\mathcal H} \partial_{c_k} = \C\A_{d, c_{j-1}}\partial_{c_k} \mathcal C_{\mathcal H}  = \C\mathsf \partial_{c_{k+1}} \A_{d, c_{j-1}}\mathcal C_{\mathcal H}  = 0,$$
where the last equality is because $\C$ has an annihilation position at $c_{k+1}$. When $k=j-1=l-2$, clearly we have $\A_{d, c_{j-1}}\partial_{c_{j-1}}=\partial_d\partial_{c_0}\cdots\partial_{c_{l-2}}\partial_{c_{l-2}}=0$, and thus $\C_{\bar{v}}\partial_{c_k} =0$.

(2) If $p_{j+1}=1$, then $u$ has a positive cut at $c_{j}$. Now $v=us_{c_j}$ and the middle block of $v$ becomes $(p_1, \ldots, p_j, t)$. Note that we have $q$ values in $p_1, \ldots, p_{j}, 1$ which are larger than $t$, and thus the middle block is normalized to $(p_1, \ldots, p_q, t, p_{q+1}, \ldots, p_{j})$. Let $\bar{t}$ be the maximum value of the tail block of $\bar{v}$. Then clearly $\max(p_1,t)\ge t>\bar t$ and condition~(1) holds for $\bar{v}$. Now for the dominant number $\bar{q}$ of $\bar{v}$, we have $\bar{q} \geq q+1$ with $t$ in the middle block of $\bar{v}$. To normalize $v$ to $\bar{v}$, we choose to apply adjacent swaps in the tail block and then the middle block. Let $C_{\mathcal T}$ be the composite of divided differences in the tail block. Then
$$\C_{\bar{v}} = \C\partial_{c_j}\mathcal C_{\mathcal T}(\partial_{c_{j-1}}\cdots\partial_{c_q})= \C\partial_{c_j}  (\partial_{c_{j-1}}\cdots\partial_{c_{q}})\mathcal C_{\mathcal T}=\C\mathsf \D_{c_q,c_j}\mathcal C_{\mathcal T},$$
where $\D_{c_q,c_j}$ is as defined in Proposition~\ref{prop:consecutive-dd}.

Note that condition~(2) requires us to prove that $\C_{\bar{v}}\partial_{c_k} = 0$ for $k=\bar{q}, \ldots, j-1$. With $\bar{q} \geq q+1$, Proposition~\ref{prop:consecutive-dd} gives $\D_{c_q,c_j}\partial_{c_k}=\partial_{c_{k-1}}\D_{c_q,c_j}$, and thus
$$\C_{\bar{v}}\partial_{c_k} = \C\D_{c_q,c_j}\mathcal C_{\mathcal T} \partial_{c_k}= \C\D_{c_q,c_j}\partial_{c_k}\mathcal C_{\mathcal T}= \C \partial_{c_{k-1}} \D_{c_q,c_j}\mathcal C_{\mathcal T} = 0,$$
where the last equality is because $\C$ has an annihilation position at $c_{k-1}$ with $\bar{q} \geq q+1$.
\end{proof}

Next we deal with the only remaining derivative children of the parent identity in the same layer. The proof is divided into four cases according to how the upward cover of the derivative child is produced. 

\begin{proposition}\label{prop:rootr-derivative}
Assume $n\ge a+m$ and $1\leq j\le r-2$ and let $\Sc_uH_j$ be a product with the return operator $\C:P_n \rightarrow P_N$ such that $u\in S_n$ is normalized w.r.t. $H_j$ with $1$ in the middle block and $u$ and $\C$ satisfy conditions~(1) and (2) of Theorem~\ref{thm:rootr-same-layer}. For each of its derivative children $\Sc_w H_{j+1}$, assume that it does not reach a stop and its normalization gives $\Sc_{\bar{w}}H_{j+1}$ with the return operator $\C_{\bar{w}}$. Then $\bar{w}$ and $\C_{\bar{w}}$ satisfy conditions~(1) and (2) too.
\end{proposition}

\begin{proof}
  Assume that $u = (\mathcal H_\downarrow\mid p_1>\cdots>p_{l-1}>1\mid \mathcal T_\downarrow)$ with $t = \max\mathcal T$ and the dominant number for $u$ is $q$. Note that the length of the middle block of $H_{j+1}$ increases by one from that of $H_j$. Now consider the four possible cases for the new permutation $w$.

In each case let $\A$ be the composite of operators for sorting in the head and tail blocks, which commute with the operators in the middle block by Proposition~\ref{prop:block-commutation}. Thus $\C\mathcal D_M=0$ for the composite $\mathcal D_M$ of middle operators implies zero for the full return operator $\C\mathcal D_M\A$ and for its continuation through any size reductions.

  (1. Adjacent cover) In this case, $w=us_{c_j}$ and the middle block of $w$ becomes $(p_1, \ldots, p_{l-1}, t, 1)$, and thus condition~(1) holds for $\bar{w}$. The position of $t$ in the normalized middle block of $\bar{w}$ depends on the dominant number $q$ of $u$. (i) If $q\le l-2$, then we have $p_{l-1}<t$, and thus $w$ has an ascent at $c_{l-2}$. In the normalization of the middle block of $w$, we can swap $p_{l-1}$ and $t$ first, and thus the resulting composite $\mathcal D_{M}$ of divided differences to normalize the middle block has $\partial_{c_{l-2}}$ as the leftmost one. Then the old annihilation position $c_{l-2}$ gives $\C\mathcal D_M=0$, and condition~(2) follows. (ii) If $q=l-1$, then we have $p_1 > \cdots > p_{l-1}> t >1$ in the middle block of $w$. Note that $t$ is larger than the maximum value in the tail block of $w$, and thus the dominant number of $\bar{w}$ is $\geq l$. In this case, condition~(2) holds trivially.

  (2. Middle cover) In this case, some value $p_i<t~(1 \leq i \leq l-1)$ is swapped with $t$ to form $w$ from $u$, and now the middle block becomes $(p_1,\ldots,p_{i-1},t,p_{i+1},\ldots,p_{l-1},1,p_i)$. Since $t$ in the new middle block is larger than the maximum value in the tail block of $w$, we know that condition~(1) holds. Next consider two cases according to whether there exists some value ahead of $p_i$ which is smaller than $t$: this depends on the dominant number $q$. Note that for the swap to be a valid one, we require $p_i <t$ which means that $q<i$. (i) If $q < i-1$, then $p_{i-1}<t$ and $w$ has an ascent at $c_{i-2}$. Note that with $i-2 \geq q$, we have $\C \partial_{c_{i-2}}=0$. As in case (1), we have $\C \mathcal D_{M}=0$ and condition~(2) follows, where $\mathcal D_{M}$ is the composite of divided differences to normalize the middle block of $w$ which has $\partial_{c_{i-2}}$ as the leftmost one. (ii) Otherwise if $q=i-1$, then the middle block of $w$ is $(p_1, \ldots, p_q, t,  p_{q+2}, \ldots, p_{l-1}, 1, p_{q+1})$. The normalization of $w$ only needs to send $p_{q+1}$ to the position $q+2$, and the corresponding composite of divided difference is $\D_{c_{q+1}, c_{l-1}}$ as defined in Proposition~\ref{prop:consecutive-dd}. Then we have $\C_{\bar w}=\C \D_{c_{q+1},c_{l-1}}\A$. Note that for $\bar{w}$, its dominant number $\bar{q} \geq q+1$, and to verify condition~(2) we must prove $\C_{\bar{w}} \partial_{c_k} = 0$ for $k = \bar{q}, \ldots, l-1$. In the possible case $k=q+1$, we have $\C_{\bar{w}} \partial_{c_k} =\C \D_{c_{q+1},c_{l-1}}\partial_{c_{q+1}}\A=0$; for $k > q+1$, by Proposition~\ref{prop:consecutive-dd} we have $\C_{\bar{w}} \partial_{c_k} =\C \D_{c_{q+1},c_{l-1}}\partial_{c_k}\A=\C\partial_{c_{k-1}}\D_{c_{q+1},c_{l-1}}\A=0$, where the last equality is derived from condition~(2) for $\C$ since $q\le k-1\le l-2$.

  (3. Head cover) In this case, some value $v\in \mathcal H$ is swapped with $t$ to form $w$ from $u$, and since this is an upward cover with $v<t$, we know that $v$ needs to be greater than all the values in the middle block of $u$ which are smaller than $t$. That is, $v > p_{k}$ for $k=q+1, \ldots, l-1$. After the swap the middle block of $w$ becomes $(p_1, \ldots, p_{l-1}, 1, v)$, and its normalization only needs to move $v$ to the position at $q+1$, and thus the corresponding composite of divided differences is $\D_{c_q, c_{l-1}}$ as defined in Proposition~\ref{prop:consecutive-dd}. Clearly the normalized new middle block of $\bar{w}$ ends with $1$, and condition~(1) holds for $\bar{w}$. With the new dominant number $q'\geq q$, the proof for condition~(2) for $\C_{\bar{w}}$ is similar as in case (2). 

  (4. Tail cover) In this case, some value $v \in \mathcal T$ is swapped with $1$ to form $w$ from $u$. Since $t = \max \mathcal T$, a tail cover uses $v\ne t$ with $1<v<t$. After the swap the middle block of $w$ becomes $(p_1, \ldots, p_{l-1}, v, t)$. With $t$ in this middle block, we know that condition~(1) holds for $\bar{w}$. Next we prove condition~(2) for $\C_{\bar{w}}$ in two cases. (i) If $v> p_{l-1}$, then $w$ has an ascent at $c_{l-2}$. With $p_{l-1} < v < t$, we know that the dominant number $q$ satisfies $q\leq l-2$, and thus by the assumption on $\C$ we have $\C\partial_{c_{l-2}} = 0$. Then, as in case (1.i), condition~(2) holds for $\C_{\bar{w}}$. (ii) Otherwise we have $p_{l-1}>v$, and thus normalization of the middle block of $w$ only needs to move $t$ to the position at $q+1$, and thus the corresponding composite of divided differences is $\D_{c_q, c_{l-1}}$ as defined in Proposition~\ref{prop:consecutive-dd}. With $t=\max \mathcal T$ in the middle block, we know that the dominant number of $\bar{w}$ satisfies $\bar{q}\geq q+1$. Then for any $k=\bar{q}, \ldots, l-1$, by the assumption on $\C$ we have $\C\mathsf \partial_{c_{k-1}} =0$, for we have $q \leq k-1 \leq l-2$. Then by Proposition~\ref{prop:consecutive-dd} we have $\C_{\bar{w}} \partial_{c_k} =\C\D_{c_q,c_{l-1}}\partial_{c_k}\A=\C\partial_{c_{k-1}}\D_{c_q,c_{l-1}}\A=0$, and condition~(2) is proved for $\C_{\bar{w}}$. 
\end{proof}

When $j=r-1$, the child instead has the terminal factor $H_r$ and is treated by the independent Row constructions and stop checks in Section~\ref{sec:root}. Now the proof of Theorem~\ref{thm:rootr-same-layer} for the products in the same layer in the induction follows naturally. 

\begin{proof}[Proof of Theorem~\ref{thm:rootr-same-layer}]

We prove conditions~(1) and (2) simultaneously by induction
on the number of applications of the parent identity to produce products on the same layer.

Starting from a product with the right factor $H_0$, the first appearance of $H_1$ is as a derivative child of a product
with $H_0$. Then by Proposition~\ref{lem:first-entry}, both conditions hold after its normalization if no stop
is reached. Assume now that a normalized product $\Sc_uH_j$ with its
return operator $\C$ satisfies both conditions. Since $u$ is normalized, condition~(1) guarantees that $u$
has a positive cut, either at $d$ or at $c_j$. Applying the parent identity at this cut, we obtain the
following children:
\begin{enumerate}
    \item[(i)] For the same-right child, both conditions hold
    after normalization by
    Proposition~\ref{prop:rootr-same-right}.

    \item[(ii)] If the positive cut is at $d$, the derivative children
    have right factor $B_j$ and belong to a lower layer.

    \item[(iii)] If the positive cut is at $c_j$, the derivative children
    have right factor $H_{j+1}$. For $j+1<r$, both conditions hold
    after normalization by Proposition~\ref{prop:rootr-derivative}.
\end{enumerate}

For the children which continue on the same layer without
reaching a stop, both conditions are therefore preserved: this completes the induction. Note that the preservation argument also applies when the same-layer recursion starts from an independent sorted product $\Sc_uH_j$ with $p_j>\max\mathcal T$ and identity return: $q\ge j$ makes the annihilation interval empty, and legal size reductions up to a stop preserve the conditions.
\end{proof}

\noindent{\bf Illustrative example}

Consider $a=m=r=3$, $N=7$, and the product $\Sc_{3217654}H_0$.
We follow one sequence of products in the same layer to illustrate
both conditions of Theorem~\ref{thm:rootr-same-layer}. %

The initial permutation $\pi=(321\mid7654)$ is normalized w.r.t. $H_0$ and has a positive cut at $3$. Consider the tail cover $t_{3,7}$ which exchanges
$1$ and $4$, and the corresponding derivative
child is $\Sc_{3247651}H_1$, with the identity return operator. For $H_1$ we have
the following normalization:
\[
 (32\mid47\mid651)
 \xrightarrow{s_3}(32\mid74\mid651)
 \xrightarrow{\text{size reduction}}(21\mid63\mid54).
\]
Thus we have the ordinary equality $\Sc_{3247651}H_1  =\partial_3^{(7)}L_6(\Sc_{216354}H_1)$. Set $\C_1=\partial_3^{(7)}L_6:P_6\to P_7$. The normalized
permutation $216354$ has middle block $(6,3)$ and tail block
$(5,4)$. Here $p_1=6>5$ and $q=1$, so condition~(1) holds and
condition~(2) is empty. Its positive cut is $d=2$.

Next take the same-right child at $d=2$, with left permutation
$261354$. It is normalized w.r.t. $H_1$ as follows:
\[
 (26\mid13\mid54)
 \xrightarrow{s_1}(62\mid13\mid54)
 \xrightarrow{s_3}(62\mid31\mid54).
\]
The new normalized product $\Sc_{623154}H_1$ has the return operator $\C_2=\C_1\partial_2^{(6)}\partial_1^{(6)}\partial_3^{(6)}$. Its middle ends with $1$, so condition~(1) holds, but now its
dominant number is $q=0$. Condition~(2) is no longer empty:
it requires the annihilation position $c_0=3$. In fact, we have
\[
 \C_2\partial_3^{(6)}
 =\C_1\partial_2^{(6)}\partial_1^{(6)}(\partial_3^{(6)})^2=0.
\]

Finally the positive cut for $623154$ is $c_1=4$. Consider its
adjacent derivative child $\Sc_{623514}H_2$ with the permutation $623514$, whose normalization is
\[
 (62\mid351\mid4)\xrightarrow{s_3}(62\mid531\mid4).
\]
The return operator for the normalized child $\Sc_{625314}H_2$ is therefore
$\C_2\partial_3^{(6)}=0$. It follows that this child product's entire
contribution $\C_2(\Sc_{623514}H_2)$ is zero. This illustrates why
we need to keep the annihilation positions of the return operator,
rather than only the comparison condition for the permutation.
For the steps displayed above, one can check that no degree or size stop is reached. 

\section{General two-row Schur polynomial: the lower layer}\label{sec:lower}

Consider a product $\Sc_u H_j$ with $1\leq j < r$ and $u\in S_n~(n\ge a+m)$ normalized w.r.t. $H_j$ as $u = (\mathcal H_\downarrow\mid p_1>\cdots>p_{l}\mid \mathcal T_\downarrow)$ with $1$ at the tail of $\mathcal H$ and the return operator for $\Sc_u H_j$ is $\C: P_n \rightarrow P_N$. Then by the two conditions of Theorem~\ref{thm:rootr-same-layer} we know that $p_1 > \max \mathcal T$ and $\C$ has annihilation positions at $c_q, \ldots, c_{j-1}$, where $q\geq 1$ is now the dominant number of $u$. In this case $u$ has a positive cut at $d$, and the parent identity will produce derivative children in the form $\Sc_w B_j$. We fix this notation throughout this section. 

Note that $B_j = \tilde{H}_{j-1}$, where $\tilde{\cdot}$ means that the polynomial is on a lower layer with $\tilde{a}=a+1$, $\tilde{m}=m-1$, and $\tilde{r}=r-1$. For $j\ge2$, with $B_j=\tilde H_{j-1}$, we know that the symmetry blocks of $B_j$ are
$$\underbrace{1,\ldots,a}_{\text{head}}
 \ \big|\ \underbrace{a+1,\ldots, a+j}_{\text{middle}}
 \ \big|\ \underbrace{a+j+1,\ldots,n}_{\text{tail}}.$$
 So the length of the head block of $B_j$ increases by 1 from that of $H_j$ and that of the middle block decreases by 1. For $j=1$, we have $B_1=s_{(m-1,r-1)}(\p{x}_{a+1})$ and the head and middle blocks above merge into the first $a+1$ positions.
\par

We first study the form of the middle block of $w$ in the derivative child $\Sc_wB_j$. For $j\ge2$, there are four possible types of upward covers producing $\Sc_wB_j$: (1) Adjacent cover: $1$ and $p_1$ are swapped; (2) Head cover: some $v \in \mathcal H$ with $v < p_1$ is swapped with $p_1$; (3) Middle cover: some $p_k~(2\leq k \leq l)$ is swapped with $1$; (4) Tail cover: some $v\in \mathcal T$ with $v < p_l$ is swapped with $1$. In fact, one can check that in cases (1), (2), and (4) the middle block of $w$ is $(p_2, \ldots, p_l)$, which is already sorted decreasingly, and in case (3) it is $(p_2, \ldots, p_{k-1}, 1, p_{k+1}, \ldots, p_l)$. In particular, when $k=l$ in case (3), the middle block is also the decreasing block $(p_2, \ldots, p_{l-1}, 1)$. 

\begin{proposition}\label{prop:condition2-HtoB}
Let $\Sc_wB_j$ be a derivative child of the product above. Assume that its normalization does not reach a stop and gives
$\Sc_{\bar w}B_j$ with the return operator $\C_{\bar w}$. Then
$\C_{\bar w}$ has annihilation positions $c_q,\ldots,c_{l-2}$.
Moreover, for a middle cover selecting $p_k$ with $2\le k<l$, the following statements hold:
\begin{enumerate}[label=\textup{(\roman*)}]
\item if $k\le q < l$, then $c_{q-1}$ is also an annihilation position of $\C_{\bar w}$;
\item if $q<k<l$, then $\C_{\bar w}=0$.
\end{enumerate}
\end{proposition}

\begin{proof}
  When $j=1$, we have $l=2$ and with $q\ge1$, we know that the interval $c_q, \ldots, c_{l-2}$ is empty and all the properties to be proved hold trivially. Assume now $j\ge2$ and consider the block-sorting part of the normalization of $w$, with the convention preceding Theorem~\ref{thm:rootr-same-layer}. Let $\C_{H}$ and $\C_{T}$ be the composites of operators for normalizing the head and tail blocks of $w$ relative to $B_j$, respectively. Next we investigate the normalization for the middle block of $w$, and according to its form we have two cases. 

  In cases (1), (2), and (4) the middle block of $w$ is  $(p_2, \ldots, p_l)$ and for the middle cover with $k=l$ it is $(p_2, \ldots, p_{l-1}, 1)$, both sorted decreasingly. Then $\C_{\bar w}= \C \C_{H}\C_{T}$, and for any $i=q, \ldots, l-2$ we have
  $$\C_{\bar w} \partial_{c_i}= \C \C_{H}\C_{T}\partial_{c_i} = \C \partial_{c_i}\C_{H}\C_{T}=0.$$

  For the middle cover with $k<l$ the middle block of $w$ is $(p_2, \ldots, p_{k-1}, 1, p_{k+1}, \ldots, p_l)$, and its normalization only moves $1$ to the tail of the block. Therefore the corresponding composite of operators is $\A_{c_{k-1},c_{l-2}}:=\partial_{c_{k-1}}\partial_{c_k}\cdots\partial_{c_{l-2}}$ as defined in Proposition~\ref{prop:consecutive-dd} and then $\C_{\bar{w}}=\C \A_{c_{k-1},c_{l-2}} \C_{H}\C_T$. Then we have $ \A_{c_{k-1},c_{l-2}} \partial_{c_i} = \partial_{c_{i+1}} \A_{c_{k-1},c_{l-2}}$ for $i=k-1, \ldots, l-3$ and $ \A_{c_{k-1},c_{l-2}}\partial_{c_{l-2}}=0$.

  If $q=l$, the original interval and the additional requirements are empty. Suppose first that $k\le q<l$. Then for $q-1\le i\le l-3$, we have $q\le i+1\le l-2$ and thus $c_{i+1}$ is an annihilation position for $\C$. Then we have
  $$\C_{\bar{w}}\partial_{c_i} =\C  \A_{c_{k-1},c_{l-2}}\partial_{c_i}\C_{H}\C_{T}=\C \partial_{c_{i+1}} \A_{c_{k-1},c_{l-2}} \C_{H}\C_{T}=0.$$
  Together with $ \A_{c_{k-1},c_{l-2}}\partial_{c_{l-2}}=0$, we prove part (i) of the proposition. Then for $q<k<l$, now we have $q\le k-1\le l-2$ and thus
  $$ \C_{\bar{w}}= \C \A_{c_{k-1},c_{l-2}} \C_{H}\C_{T}= \C\partial_{c_{k-1}} \partial_{c_k}\cdots\partial_{c_{l-2}}  \C_{H}\C_{T}=0,$$
  for $\C$ has an annihilation position at $c_{k-1}$. We prove part (ii) of the proposition.
\end{proof}

For the product $\Sc_{\bar w}B_j$ and its return operator $\mathcal C_{\bar w}$ in Proposition~\ref{prop:condition2-HtoB}, we know that $\C_{\bar w}$ has annihilation positions $c_q,\ldots,c_{l-2}$. Then by Proposition~\ref{prop:dd-transfer}, we have $\mathcal C_{\bar w}(\Sc_{\bar w}B_j)=\mathcal C_{\bar w}(\Sc_{\bar w}^{(b)}B_b)$ for any integer $b$ with $q\le b\le j$, with $\Sc_{\bar w}^{(b)}:=\partial_{c_b}\cdots\partial_{c_{j-1}}\Sc_{\bar w}$. In particular, the choice $b=j$ is allowed and in this case an empty transfer happens. When the additional position $c_{q-1}$ is available, $b=q-1$ is also allowed. Next we choose specific values for $b$ in different cases and prove that for these choices the following properties hold: (1) $\Sc_{\bar w}^{(b)}$ is still a Schubert polynomial, say $\Sc_{v}$. (2) Normalize $v$ w.r.t. $B_b$ to get $\bar v$, then, for $b\geq 2$, the middle block of $\bar v$, which is of length $b$, has the first $b-1$ values greater than any value of its tail block. Recall that when $w$ is obtained by a middle cover, some $p_k~(2\leq k \leq l)$ is swapped with $1$ in $u$. Then the value we choose for the end position is
\begin{equation}
  \label{eq:endpoint}
  b=
\begin{cases}
\min(q,j),
& \text{for an adjacent, head, or tail cover, or a middle cover with } k=l,\\
\min(q-1,j),
& \text{for a middle cover with } k~\text{such that } 2\leq k \leq q,\ k<l.
\end{cases}
\end{equation}

One can find that the above cases do not cover the middle covers with indices $k$ such that $q < k < l$. In fact we have proved in Proposition~\ref{prop:condition2-HtoB}(ii) that the corresponding return operator becomes zero for these $k$ values and thus they contribute nothing to the certificate of the initial product. 

\begin{proposition}\label{prop:auxiliary}
Let $\Sc_wB_j$ be a derivative child of the product above. Then either a stop is reached, the full return is zero as in Proposition~\ref{prop:condition2-HtoB}(ii), or a new product $\Sc_{v} B_b$ with $v\in S_s~(a+m\le s\le n)$ and a return operator $\C_{v}: P_s\to P_N$ can be constructed such that $v$ is normalized w.r.t. $B_b$ and $\C(\Sc_wB_j)=\C_v(\Sc_vB_b)$. Furthermore, if $b\ge2$, then its middle block $(z_1>\cdots>z_b)$ and tail block $\mathcal T'$ satisfy $z_{b-1}>\max\mathcal T'$. 
\end{proposition}

\begin{proof}
  First check the stops and normalize $w$ w.r.t. $B_j$. If a stop is reached, then construct its positive certificate and pass it through the return operator, and this branch is complete. Otherwise let $\bar w\in S_{s}$ be the normalized permutation with $s\ge a+m$ and the corresponding return be $\C_{\bar w}:P_{s}\to P_N$. Let $\mathcal R:P_s\to P_n$ be the composite of corresponding operators of the normalization, so $\C_{\bar w}=\C \mathcal R$ and $\C(\Sc_wB_j)=\C_{\bar w}(\Sc_{\bar w}B_j)$ and by Proposition~\ref{prop:condition2-HtoB} $\C_{\bar w}$ has annihilation positions at $c_q, \ldots, c_{l-2}$. If the full return is zero as in Proposition~\ref{prop:condition2-HtoB}(ii), this finishes the branch. Otherwise choose $b$ by~\eqref{eq:endpoint}. Furthermore, when $b=\min(q-1,j)$ and $q\leq j$, we have $b=q-1$ and now Proposition~\ref{prop:condition2-HtoB}(i) guarantees that $c_{q-1}$ is also an annihilation position of $\C_{\bar w}$. As a result, by Proposition~\ref{prop:dd-transfer} we have $\C_{\bar{w}}(\Sc_{\bar w}^{(b)}B_b) = \C_{\bar{w}}(\Sc_{\bar w} B_j)=\C(\Sc_wB_j)$. When $j=1$, we have $b=1$, and the two-block normalization w.r.t.\ $B_1$ has already been completed. Take $v=\bar w$ and $\C_v=\C_{\bar w}$ in this case. For the remaining proof assume $j\ge2$.

  Next we prove that $\Sc_{\bar w}^{(b)}$ is indeed a Schubert polynomial for some permutation $\tilde{v}$. Note that $\Sc_{\bar w}^{(b)}= \partial_{c_b}\cdots\partial_{c_{l-2}} \Sc_{\bar w}$, and these successive divided difference operators correspond to applying the adjacent swaps $s_{c_{l-2}}\cdots s_{c_b}$ to $\bar{w}$. With the middle block of $\bar w$ already sorted decreasingly, each adjacent swap moves its last entry across a larger entry and is a descent. Hence we know that $\Sc_{\bar w}^{(b)}$ is equal to a nonzero Schubert polynomial $\Sc_{\tilde{v}}$ for the permutation $\tilde{v} = \bar{w}s_{c_{l-2}}\cdots s_{c_b} \in S_s$.

  Now check for a stop and perform the second normalization of $\tilde v$ w.r.t. $B_b$, checking stops after each operation. If it stops, then construct the positive certificate, pass it via the return, and finish this branch. Otherwise let $v$ be its resulting normalized permutation. Note that with $\bar{w}$ normalized w.r.t. $B_j$, $1$ is the tail of either the head or the middle block of $\bar{w}$. In the former case, $1$ stays in the new head block of $\tilde{v}$ w.r.t. $B_b$; in the latter, the successive adjacent swaps $s_{c_{l-2}}, \ldots, s_{c_b}$ move $1$ to the tail of the new middle block of $\tilde v$ w.r.t. $B_b$ (which merges with the head when $b=1$). As a result, no further size reduction occurs during normalization to obtain $v$ and thus $v\in S_s$. Let $\D: P_s \to P_s$ be the composite of operators of divided differences corresponding to the normalization from $\tilde{v}$ to $v$. Then the return operator $\C_v: P_s \to P_N$ for the product $\Sc_vB_b$ is $\C_v=\C_{\bar w}\D=\C \mathcal R\D$ and thus $\C_v(\Sc_vB_b)=\C_{\bar w}\D(\Sc_vB_b)=\C_{\bar w}(\Sc_{\tilde{v}}B_b)=\C(\Sc_wB_j)$. If $b=1$, the lower-layer Root input has been constructed and the proof is complete. Otherwise let $(z_1>\cdots>z_b)$ and $\mathcal T'$ be the middle and tail blocks of $v$ respectively. Next we prove $z_{b-1} > \max \mathcal T'$. 

  Case 1: Adjacent, head, or tail cover. In this case the middle block of $w$ w.r.t. $B_j$ is already sorted decreasingly as $(p_2, \ldots, p_l)$. Let $\mathcal T_w$ be the tail block of $w$ and $t = \max \mathcal T$, the tail block of $u$ w.r.t. $H_j$ for the parent $\Sc_uH_j$ of $\Sc_wB_j$. For the adjacent and head covers, the tail block $\mathcal T_w = \mathcal T$ is unchanged from $u$ to $w$; while for the tail cover, $\mathcal T_w$ is obtained from $\mathcal T$ by replacing one element by 1. For any cover, we have $t \geq \max \mathcal T_w$. In this case, we have $b=\min(q,j)$ and thus $b\leq q$, the dominant number of $u$. Then we know $p_1,\ldots,p_b>t\ge\max\mathcal T_w$, and thus the first $b-1$ entries $p_2, \ldots, p_b$ of the middle block of $w$ are $>\max\mathcal T_w$. If size reduction is applied $\delta\ge0$ times in the first normalization to obtain $\bar w$, write $\bar p_i=p_i-\delta$ for $i=2,\ldots,l$. Then the middle block of $\bar{w}$ is $(\bar p_2,\ldots,\bar p_l)$ and $\bar{p}_b > \max \mathcal T_{\bar{w}}$ by Proposition~\ref{prop:size-reduction}(3), where $\mathcal T_{\bar w}$ is the tail block of $\bar{w}$. Then the middle and tail blocks of $\tilde{v}$ are $(\bar{p}_2, \ldots, \bar{p}_{b}, \bar{p}_l \mid \bar{p}_{b+1}, \ldots, \bar{p}_{l-1}, \mathcal T_{\bar{w}})$. Then for the permutation $v$ sorted from $\tilde{v}$, we have $z_{b-1} = \bar{p}_b > \max \mathcal T'$, for $\mathcal T'$ is sorted from $(\bar{p}_{b+1} > \cdots > \bar{p}_{l-1}, \mathcal T_{\bar{w}})$. 

  Case 2: Middle cover with $k=l$. In this case the middle block of $w$ w.r.t. $B_j$ is also sorted as $(p_2, \ldots, p_{l-1}, 1)$ and the tail block stays the same as $\mathcal T$. In this case, with $b=\min(q,j)$ again we have $p_1,\ldots,p_b>t$. With $1$ in the middle block, no size reduction happens while normalizing $w$ to $\bar{w}$. Then the middle and tail blocks of $\tilde{v}$ w.r.t. $B_b$ become $(p_2, \ldots, p_{b}, 1 \mid p_{b+1}, \ldots, p_{l-1}, \mathcal T)$. Then for the permutation $v$, we have $z_{b-1} = p_b > \max \mathcal T'$, for $\mathcal T'$ is sorted from $(p_{b+1} > \cdots > p_{l-1}, \mathcal T)$.

  Case 3: Middle cover with $k$ such that $2\leq k \leq q$ and $k<l$. In this case, the middle block of $w$ w.r.t. $B_j$ is $(p_2, \ldots, p_{k-1}, 1, p_{k+1}, \ldots, p_l)$ and the tail block stays the same as $\mathcal T$. After the first normalization, which has no size reduction since $1$ stays in the middle, denote its middle entries by $(\tilde{p}_1, \ldots, \tilde{p}_{j})$ with $\tilde{p}_j=1$. With $b=\min(q-1, j)$ and $q \leq l = j+1$, we have $q-1 \leq j$ and thus $b=q-1$. Then $p_1, \ldots, p_{b+1} > t$ but $p_1$ and $p_k~(2\leq k \leq q)$ are absent in the middle block of $w$, and thus there are exactly $b-1$ entries $\tilde{p}_1, \ldots, \tilde{p}_{b-1} > t$. As a result, the middle and tail blocks of $\tilde{v}$ are $(\tilde{p}_1, \ldots, \tilde{p}_{b-1}, 1 \mid \tilde{p}_b, \ldots, \tilde{p}_{j-1}, \mathcal T)$. Then for the permutation $v$, we have $z_{b-1} = \tilde{p}_{b-1} > \max \mathcal T'$, for $\mathcal T'$ is sorted from $(\tilde{p}_b, \ldots, \tilde{p}_{j-1}, \mathcal T)$.
\end{proof}

\noindent{\bf Illustrative example}

Let $a=3$, $m=r=5$, and $n=N=9$, and consider the current product $\Sc_uH_4$ with $u=(9,1\mid8,7,5,4,3\mid6,2)\in S_9$ and the return operator $\C=\partial_5^{(9)}\partial_6^{(9)}\partial_5^{(9)}$. 
Clearly $u$ has a positive cut at $d=2$ and its dominant number is $q=2$. Since $l=5$, the required annihilation positions in Theorem~\ref{thm:rootr-same-layer} are $c_2=5$ and $c_3=6$. In fact, we have
\[
    \C\partial_5^{(9)}=0,\qquad
    \C\partial_6^{(9)}
    =\partial_6^{(9)}\partial_5^{(9)}
     (\partial_6^{(9)})^2=0.
\]

Consider the tail cover obtained by swapping $1$ and $2$,
which gives the derivative child $\Sc_wB_4$ with $w=(9,2,8\mid7,5,4,3\mid6,1)$. In its normalization w.r.t. $B_4$, we first apply $s_2$
and then perform a size reduction, obtaining $\bar w=(8,7,1\mid6,4,3,2\mid5)\in S_8$, and $\C_{\bar w}=\C\partial_2^{(9)}L_8$. By distant commutation and
Proposition~\ref{prop:size-reduction}, both $5$ and $6$
remain annihilation positions of $\C_{\bar w}$, as stated
in Proposition~\ref{prop:condition2-HtoB}.

According to~\eqref{eq:endpoint}, we choose
$b=\min(q,j)=2$. We can therefore obtain $\C_{\bar w}(\Sc_{\bar w}B_4) =\C_{\bar w} \bigl((\partial_5^{(8)}\partial_6^{(8)} \Sc_{\bar w})B_2\bigr)$. The corresponding changes in the permutation are
\begin{equation*}
    (8,7,1\mid6,4,3,2\mid5) \xrightarrow{s_6} (8,7,1\mid6,4,2,3\mid5) \xrightarrow{s_5} (8,7,1\mid6,2\mid4,3,5).
\end{equation*}
Normalizing the last permutation w.r.t. $B_2$ by applying
$s_7$ and $s_6$ gives $v=(8,7,1\mid6,2\mid5,4,3)$ and $\C_v=\C_{\bar w}\partial_7^{(8)}\partial_6^{(8)}$. Consequently, we have $\C(\Sc_wB_4)=\C_v(\Sc_vB_2)$. 
The middle block of $v$ has length $b=2$ and satisfies $z_{b-1}=6>5=\max\mathcal T'$. Hence $\Sc_vB_2$ satisfies the conditions of
Proposition~\ref{prop:auxiliary} and can be handled by the
auxiliary construction on the lower layer with parameters $(\tilde a,\tilde m,\tilde r)=(4,4,4)$ and $B_2=\widetilde H_1$. Its size is $8=\tilde a+\tilde m$, so it is a valid input on the lower layer.

For the same parent, consider instead the middle cover
selecting $p_3=5$. The middle block of the corresponding
derivative child w.r.t. $B_4$ is $(7,1,4,3)$.
Since $q<3<l$, its normalization gives the return operator $\C_{\bar w} =\C\partial_5^{(9)}\partial_6^{(9)}\partial_2^{(9)}=0$. This illustrates Proposition~{\color{red} \ref{prop:condition2-HtoB}(ii)}, where the entire contribution of a derivative child disappears.

\section{\texorpdfstring{Root$_r$}{Root r}: General two-row Schur polynomial}\label{sec:root}
For any $\pi\in S_N$, this section proves that a positive certificate of $\Sc_{\pi}s_{(m,r)}(\p{x}_a)$ can be constructed, where $a\ge3$, $N\ge a+m$ and $m\ge r\ge2$. In the process of construction, whenever a new product $\Sc_uF$ with a return operator $\C$ is produced, we first check the unit, degree, and size stops as explained in Section~\ref{sec:stop}. In particular, for $F = H_j$ with $0 \leq j < r$ and for $F = B_k$ with $1 \leq k < r$, the common condition for the size stop is $n=a+m-1$. Under this condition, we have
\begin{equation*}
 H_j =h_r(\p{x}_{a-1})g_{a+j}^{(n)} -h_{r-1-j}(\p{x}_{a+j})g_{a-1}^{(n)}, \qquad  B_k=h_{r-1}(\p{x}_a)g_{a+k}^{(n)} -h_{r-1-k}(\p{x}_{a+k})g_a^{(n)}.
\end{equation*}
Then the Schubert sum in the positive certificate of the product $\Sc_uH_j$ or $\Sc_uB_k$ is empty and the possibly nonzero entries in the ideal vector are, respectively,
\begin{align*}
  A_{a+j} =\Sc_u h_r(\p{x}_{a-1}), A_{a-1}=-\Sc_u h_{r-1-j}(\p{x}_{a+j}) &\mbox{ for } \Sc_uH_j,\\
  A_{a+k} =\Sc_u h_{r-1}(\p{x}_a), A_a=-\Sc_u h_{r-1-k}(\p{x}_{a+k}) &\mbox{ for } \Sc_uB_k.
\end{align*}

When $F = H_r = h_r(\p{x}_{a-1})h_{m-r}(\p{x}_{a+r})$, its behavior at $n=m+a-1$ depends on $m-r$. If $m>r$, the two required sizes are $a+r-1$ and $m+a$ respectively, and the second factor reaches a size stop with $h_{m-r}(\p{x}_{a+r})=g_{a+r}^{(n)}$, and the only possibly nonzero entry in the ideal vector is $A_{a+r}=\Sc_u h_r(\p{x}_{a-1})$; if $m=r$, then $h_{m-r}(\p{x}_{a+r})=1$ and is removed to make a valid product $\Sc_uh_r(\p{x}_{a-1})$ in the Row case, for now the required size is $r+a-1=a+m-1=n$.

Other than the stops, we also check whether the corresponding return operator $\C$ of $\Sc_uF$ becomes a zero map: if so, the product has no contribution in the positive certificate of $\Sc_{\pi}s_{(m,r)}(\p{x}_a)$ and thus can be discarded. For example, Proposition~\ref{prop:condition2-HtoB}(ii) proves that certain return operators are zero maps. 

\begin{theorem}\label{thm:rootr-complete}
For all $m\geq r\geq2$, $a\geq3$ and $N\geq a+m$, the following
statements hold.
\begin{enumerate}[label=\textup{(\roman*)}]
\item[(1)] For any $\pi\in S_N$, a finite construction gives a positive
certificate of $\Sc_{\pi}s_{(m,r)}(\p{x}_a)$, with Schubert polynomials of lengths $\ell(\pi)+m+r$.
\item[(2)] For any $1\leq j<r$ and $\pi\in S_N$ of the form
\[
 \pi=(\mathcal H_\downarrow\mid p_1>\cdots>p_{j+1}
                      \mid\mathcal T_\downarrow),
 \qquad p_j>\max\mathcal T,
\]
a finite independent construction starting with the identity return operator gives a positive certificate of $\Sc_{\pi}H_j$, with Schubert polynomials of lengths $\ell(\pi)+m+r-j$.
\end{enumerate}
\end{theorem}

\begin{proof}
  We prove the two statements (1) and (2) simultaneously by strong induction on the number $r$ of boxes in the second row for all the legal choices of $a,m,N$. The base case for the induction is when $r=2$. Then statement (1) is Root$_2$ and thus proved in Theorem~\ref{thm:base-root}, and (2) only needs to deal with $\Sc_{\pi}H_1$, explicitly proved as the independent auxiliary conclusion of Theorem~\ref{thm:base-root}. Now fix $r\geq 3$ and assume that the two statements are true for all values smaller than $r$ with legal choices of $a,m,N$. Next we prove them for $r$. \vspace{5mm}

  For the fixed $r$ and admissible parameters $a,m,,N$, we prove the following inner results for the current product $\Sc_uH_j$ and its return operator $\C$ in preparation for proving the two statements. For $a+m-1\le n\le N$, $u\in S_n$ and $0\leq j\leq r$, consider the product $\Sc_uH_j$ and its associated return operator $\C:P_n\to P_N$. Suppose that one of the following holds:
\begin{enumerate}[label=\textup{(\alph*)}]
\item A stop has been reached, the return operator is proved zero, or $j=r$.
\item $n\geq a+m$, $j=0$, and $u$ is normalized w.r.t. $H_0$.
\item $n\geq a+m$, $1\leq j<r$, and $u$ is normalized w.r.t. $H_j$.
     Moreover, let $l=j+1$ and $q=\#\{k:p_k>\max\mathcal T\}$, where $\mathcal T$ is the tail block of $u$. We have
     \begin{equation*}%
     p_l=1\ \text{or}\ p_1>\max\mathcal T,\qquad
     \C\partial_{c_k}^{(n)}=0 \mbox{ for each } k~(q\leq k\leq l-2).
     \end{equation*}
\end{enumerate}
Then a finite construction gives a positive certificate of
$\C(\Sc_uH_j)$ in $P_N$, with all the Schubert polynomials of length $\ell(u)+m+r-j+\gamma(\C)$, where $\gamma(\C)$ is the total degree shift from the return operator, with shift $-1$ for a divided difference and shift $s$ for a lift $L_s$.

Define the following measure for a product
$\Sc_uH_j$ with $u\in S_n$
\begin{equation*}
 \nu(n,u,j)=n+D_n-\ell(u)+\deg(H_j) =n+D_n-\ell(u)+m+r-j. 
\end{equation*}
Since $D_n \geq \ell(u)$ and $r \geq j$, this is a
nonnegative integer. We prove the inner results by strong induction on the measure $\nu$. First consider the base case. Since \(n\geq a+m-1\), \(\ell(u)\leq D_n\), and \(j\leq r\), we have \(\nu\geq a+2m-1\). When \(\nu=a+2m-1\), necessarily we have \(n=a+m-1\), \(D_n=\ell(u)\), and \(r=j\). Consequently, the degree of the current product is \(D_n+m>D_n\), so the corresponding product reaches a degree stop and its positive certificate can be constructed directly and passed through $\C$.

Fix $\nu$ now and assume that the inner results hold for all inputs satisfying the inner assertion with measure smaller than $\nu$. Let $\Sc_uH_j$ with $u\in S_n$ be a product with measure $\nu$ and return operator $\C:P_n\to P_N$ and write $F=H_j$ and $E=\ell(u)+\deg F+\gamma(\C)$. If (a) holds for $\Sc_uH_j$, then either the whole contribution is zero when $\C$ is a zero map, or the positive certificate of $\Sc_uH_j$ can be constructed in $P_n$, as discussed at the beginning of this section and passed through $\C$. In either case the returned certificate is complete. If (b) holds, then we are dealing with $\Sc_uH_0$, and $u$ has a positive cut at $a$. If (c) holds, then we know that $u$ either has a positive cut at $d=a-1$ or at $c_j= a+j$. Whether (b) or (c) holds, write $F=H_j$ and consider a positive cut $i$ of $u$. Then by the parent identity we have
\begin{equation*}%
 \C(\Sc_uF)=\C\partial_i(\Sc_vF)
       +\sum_{w\in\{v\}\cup\mathcal E_i(u)}\C(\Sc_wG)
       +\C(J_{u,i}G),
     \end{equation*}
     where $v=us_i$ and $G=\partial_iF$. To construct the positive certificate of $\C(\Sc_uF)$, we need the returned certificates of the children of $\Sc_uF$. For every child we first check stops and any proved whole zero return. We finish the branch at the first such condition, and only continuing children enter the recursive cases below.

     For the same-right child $\Sc_vF$, its return operator is $\C\partial_i$. Since $\ell(v)=\ell(u)+1$, its measure is $\nu-1$ before normalization. If a stop is reached, construct its certificate accordingly and apply $\C\partial_i$. Otherwise normalize $v$ to $\bar{v}$ w.r.t. $F$ and let $\D$ be the composite of the corresponding operators in the normalization, so the actual normalized return is $\C\partial_i\D$. If a stop or a proved zero return occurs during normalization, use the corresponding certificate with the return operator at that point. Otherwise, when $j=0$ it is again of type (b), and for $1\leq j<r$ the new product $\Sc_{\bar v}F$ is of type (c) by Proposition~\ref{prop:rootr-same-right}. Note that in either case, the measure of $\Sc_{\bar v}F$ is at most $\nu-1$, since each normalization step decreases the measure by one while the right factor is unchanged. For a continuing normalized same-right child, apply the inner induction hypothesis to obtain its returned certificate in $P_N$. %

     Consider the derivative child $\Sc_wG$ at a right cut: if $j=0$, then $i=a$ and $G=H_1$; otherwise $j\geq1$ and $i=c_j$, then $G=H_{j+1}$. For each $w\in\{v\}\cup\mathcal E_i(u)$, its current return operator stays as $\C$, and from the parent identity we have $\ell(w)=\ell(u)+1$ and $\deg G=\deg F-1$, and thus the corresponding measure becomes $\nu(n,w,j+1)=\nu-2$. In particular, the degree of each derivative child, before normalization, is the same as that of the parent. First check stops for every derivative child and use its returned certificate if it stops. When no stop is reached, if $j+1=r$ the right factor is $H_r$ now and its returned certificate is constructed as in case (a), completing this child. Otherwise normalize $w$ to $\bar{w}$ w.r.t. $H_{j+1}$ while checking stops. If no stop is reached, the new product $\Sc_{\bar{w}}H_{j+1}$ is of type (c) by Proposition~\ref{lem:first-entry} for $j=0$ and Proposition~\ref{prop:rootr-derivative} for $j\ge1$. Note that its measure has not increased with normalization, so its positive certificate in $P_N$ can be constructed by induction on the measure. 

     For each derivative child $\Sc_wG$ at a left cut at $d$ with $F=H_j~(1\leq j < r)$, we have $G=B_j$ and its return operator stays as $\C$. Check every derivative child $\Sc_w B_j$ for stops first and use its returned certificate if a stop is reached. Otherwise perform the first normalization w.r.t. $B_j$ in Proposition~\ref{prop:auxiliary}. In the normalization process, if a stop is reached, construct its certificate accordingly and return it through the operators recorded at the stop. For a child still continuing after the first normalization, if the middle cover has $q<k<l$, Proposition~\ref{prop:condition2-HtoB}(ii) gives a zero return and its contribution is zero. For the other continuing children choose $b$ by~\eqref{eq:endpoint}, and use the transfer and second normalization of Proposition~\ref{prop:auxiliary}. If no stop is reached, there exists $v\in S_s$ and a return operator $\C_v: P_s\to P_N$ for $\Sc_vB_b$ such that $\C(\Sc_wB_j)=\C_v(\Sc_vB_b)$.

The product $\Sc_vB_b$ belongs to the lower layer with legal parameters
\begin{equation*}%
 (\tilde a,\tilde m,\tilde r)=(a+1,m-1,r-1),\qquad
 B_b=\tilde H_{b-1},\qquad \tilde a+\tilde m=a+m\leq s.
\end{equation*}
Here $\tilde a\geq3$ and $\tilde m\geq\tilde r\geq2$.
If $b=1$, invoke assertion~(1) of the theorem on a lower layer $\tilde{r}$. If $b\geq2$, then for $B_b = \tilde H_{b-1}$ we have $b-1<\tilde r$ and by Proposition~\ref{prop:auxiliary} we know that $\Sc_vB_b$ is the case in assertion~(2) of the theorem on a lower layer $\tilde{r}$. Both calls are independent constructions in $P_s$, beginning with their own identity return, and the resulting full certificate is then returned through $\C_v$.

Next we verify a similar degree invariant, but this time with the shift from the return operator, as in the proof of Theorem~\ref{thm:row}. We first consider the normalization process. If normalization takes the product $\Sc_yQ$ with the return operator $\mathcal B$ to $\Sc_{\bar y}Q$ with a relative return $\mathcal R$, then
\begin{equation}\label{eq:rootr-normalization}
  \ell(y)+\deg Q+\gamma(\mathcal B)
  =
  \ell(\bar y)+\deg Q+\gamma(\mathcal B\mathcal R).
\end{equation}
This is because each adjacent ascent swap increases the length
by one and appends a divided difference of shift $-1$. Each
size reduction from size $t$ to $t-1$ decreases the length
by $t-1$ and appends the size lifting $L_{t-1}$ of shift $t-1$.

For the current product $\Sc_uH_j$ with a return operator
$\C$, write $F=H_j$ and define $E=\ell(u)+\deg F+\gamma(\C)$. For the same-right child $\Sc_vF$, we have
$\ell(v)=\ell(u)+1$ and its return operator is $\C\partial_i$.
Therefore
\[
    \ell(v)+\deg F+\gamma(\C\partial_i)
    =\ell(u)+1+\deg F+\gamma(\C)-1=E.
\]
For each right derivative child $\Sc_zG$, where
$z\in\{v\}\cup\mathcal E_i(u)$ and $G=H_{j+1}$, its return
operator remains $\C$. Since $\ell(z)=\ell(u)+1$ and
$\deg G=\deg F-1$, we have
\[
    \ell(z)+\deg G+\gamma(\C)
    =\ell(u)+1+\deg F-1+\gamma(\C)=E.
\]
In both cases, any subsequent normalization preserves $E$
by~\eqref{eq:rootr-normalization}.

For its left derivative child, the cover increases the length
by one and the change from $H_j$ to $B_j$ decreases the right
degree by one. Hence this child stays with the same value $E$.
The additional step in Root$_r$ is the transfer from $B_j$ to
$B_b$. In this transfer, $j-b$ divided differences are moved
from the right factor to the left factor. Since they act by
descents on the normalized left permutation, its length
decreases by $j-b$. At the same time, we have the same degree
increase from $\deg B_b-\deg B_j=j-b$. The return operator
is unchanged during the transfer, so these two changes cancel.
Both normalizations preserve $E$ by
\eqref{eq:rootr-normalization}. In the independent lower-layer
call, the positive certificate is constructed for $\Sc_vB_b$.
Returning it through $\C_v$ adds $\gamma(\C_v)$ to the length
of every surviving Schubert polynomial in the
positive certificate, giving the same value $E$.

We have thus proved that the degrees of our products after applying their return operators are invariant throughout the recursion. As in the Row case, at a unit stop the length of the resulting Schubert polynomial is equal to the degree of the corresponding product. For the terminal right factor $H_r=h_r(\p{x}_{a-1})h_{m-r}(\p{x}_{a+r})$, the two successive Row constructions increase the length by $r$ and $m-r$, respectively. Thus the resulting Schubert polynomials have
length $\ell(u)+m$. When $m=r$, the second factor is $1$ and only one Row construction is needed. After applying the return operator $\C$, the surviving Schubert polynomials have length $\ell(u)+m+\gamma(\C)=E$. For a lower-layer call, by the outer induction hypothesis, the Schubert polynomials in the positive certificate of $\Sc_vB_b$ have length $\ell(v)+\deg B_b$. Since the degree invariant is preserved in passing to the lower-layer product, those surviving after applying $\C_v$ have length $\ell(v)+\deg B_b+\gamma(\C_v)=E$. The degree stops, size stops and zero returns contribute no
Schubert polynomials. Therefore all the Schubert polynomials
retained in the positive certificate of $\C(\Sc_uH_j)$ have
the same length $E=\ell(u)+m+r-j+\gamma(\C)$.
This proves the length assertion of the inner induction. \vspace{5mm}

Now we have completed the proof of the inner results for this layer $r$ based on the induction hypothesis on lower layers of the theorem, and next we prove the theorem for $r$. For (1), start from $\Sc_{\pi}H_0$ with identity return and normalize. If a stop is reached, use its certificate and apply the return operator. Otherwise the normalized product satisfies (b) of the inner assertion with the return operator obtained
in normalization. By the inner assertion its returned certificate can be constructed. 

For (2), start from $\pi=(\mathcal H_\downarrow\mid p_1>\cdots>p_{j+1} \mid\mathcal T_\downarrow)$ and the identity return operator. From $p_j>\max\mathcal T$ we know that $p_1>\max\mathcal T$ and $q\geq j$, and thus the annihilation interval is empty. To make $\pi$ normalized, successive size reduction may need to be applied. If no stop is reached, by Proposition~\ref{prop:size-reduction} we know that the normalized permutation $\bar\pi$ satisfies the conditions of (c) of the inner assertion. So the product ${\Sc_{\bar\pi}}H_j$ is of type (c) with the return operator obtained through any successive size liftings.  By the inner assertion its returned certificate can be constructed. In both cases the initial return is the identity, so the invariant starts at the degree of the initial product, which is $\ell(\pi)+m+r$ in (1) and length $\ell(\pi)+m+r-j$ in (2) respectively. This completes our inductive proof of the theorem.
\end{proof}

\noindent{\bf Illustrative example}

We return to the product $\Sc_{3217654}s_{(3,3)}(\p{x}_3)$ considered in the illustrative example
for the same layer in Section~\ref{sec:same}, where $a=m=r=3$ and $N=7$. The length of the initial permutation is $9$, so the degree
invariant is $E=9+6=15$. The initial measure is $\nu=7+21-9+6=25$.

Recall that the derivative child $\Sc_{3247651}H_1$ is
normalized to $\Sc_{216354}H_1$ with the return operator $\C_1=\partial_3^{(7)}L_6:P_6\to P_7$. The measure of this normalized product is
$6+15-5+5=21$. Its degree after return is $\ell(216354)+\deg H_1+\gamma(\C_1)=5+5+5=15$. The permutation $216354=(21\mid63\mid54)$ has a positive
cut at $d=2$. Applying the parent identity at this cut gives 
\begin{equation*}
    \Sc_{216354}H_1 =\partial_2^{(6)}(\Sc_{261354}H_1)+(\Sc_{261354}+\Sc_{612354} +\Sc_{236154})B_1+J_{216354,2}B_1,
\end{equation*}
where $B_1=s_{(2,2)}(\p{x}_4)$.

We follow the derivative child $\Sc_{236154}B_1$, and its normalization w.r.t. $B_1$ gives $\Sc_{632154}s_{(2,2)}(\p{x}_4)$ with the return operator $\C_2=\C_1\partial_2^{(6)}\partial_1^{(6)}\partial_2^{(6)}$. It is a valid Root$_2$ product on the lower layer with
parameters $(\tilde a,\tilde m,\tilde r)=(4,2,2)$.
Again, the degree invariant is preserved:
\[
    \ell(632154)+\deg B_1+\gamma(\C_2)
    =9+4+2=15.
\]

To see how a Schubert polynomial is eventually produced,
we follow a sequence of children in this lower-layer
construction. Write $\widetilde H_1 =h_2(\p{x}_3)h_1(\p{x}_5)-h_3(\p{x}_3)$. The following table gives the right factor and the permutation of the product obtained by applying the indicated operation.
\[
\begin{array}{l|c|c}
\text{Operation} & \text{Right factor}
    & \text{Permutation}\\
\hline
\text{Initial Root}_2
    & s_{(2,2)}(\p{x}_4) & (6321\mid54)\\
\text{Adjacent cover }t_{45}
    & \widetilde H_1    & (632\mid51\mid4)\\
\text{Adjacent cover }t_{56}
    & h_2(\p{x}_3)      & (632\mid541)\\
\text{Size reduction}
    & h_2(\p{x}_3)      & (521\mid43)\\
\text{Front cover }t_{24}
    & h_1(\p{x}_4)      & (5412\mid3)\\
\text{Normalization by }s_3
    & h_1(\p{x}_4)      & (5421\mid3)\\
\text{Front cover }t_{35}
    & 1                & (54312)
\end{array}
\]
The last product reaches a unit stop and gives the Schubert
polynomial $\Sc_{54312}$ with zero ideal vector.

We now return this Schubert polynomial along the recursion.
First, in the lower-layer construction, we have
\[
    54312\xrightarrow{\partial_3^{(5)}}54132
    \xrightarrow{L_5}652431.
\]
Applying the return operator $\C_2$ gives
\begin{equation*}
    652431 \xrightarrow{\partial_2^{(6)}}625431
     \xrightarrow{\partial_1^{(6)}}265431
     \xrightarrow{\partial_2^{(6)}}256431 \xrightarrow{L_6}3675421
     \xrightarrow{\partial_3^{(7)}}3657421.
\end{equation*}
Thus this unit stop contributes one occurrence of
$\Sc_{3657421}$ to the Schubert sum of the initial product.
Its length is $15$, as required by the degree invariant.

This example illustrates one branch of the construction,
including the decrease of the measure on the same layer,
the recursive call on a lower layer, and the return of a
Schubert polynomial produced at a unit stop. The remaining
children and the ideal vectors are assembled according
to the parent identity.

\section{Yet another algebraic interpretation for Schubert structure constants}\label{sec:another}
In this section we work in the same algebraic setting of $P_n$ and $A_n$, and using the known positivity of the structure constants we present another algebraic interpretation for Schubert structure constants using a mixed reduction of a product of two Schubert polynomials in $P_n$ modulo full Schubert polynomials and the Gr\"{o}bner basis of $I_n$.

We use the monomial order fixed in Section~\ref{sec:certificate}. Recall that the ordered set $\p{g}^{(n)}=(g_1^{(n)},\ldots,g_n^{(n)})$ is a reduced monic Gr\"obner basis of $I_n$ w.r.t. $\succ$, and the leading monomials are $(x_1^n,x_2^{n-1},\ldots,x_n)$. Let
\begin{equation}\label{s9:standard}
 C_n=\{\p{\alpha} \in\Z_{\ge0}^n:0\le\alpha_i\le n-i\},\qquad
 V_n=\bigoplus_{\p{\alpha}\in C_n}\Z \p{x}^{\p{\alpha}}.
\end{equation}
Since $\p{g}^{(n)}$ is a monic Gr\"obner basis of $I_n$, the standard monomials form an integer basis of $A_n$. Therefore we have $P_n=V_n\oplus I_n$ as integer modules. A monomial is said to be \emph{standard} if its exponent lies in $C_n$. Then the largest degree of a standard monomial is $D_n=n(n-1)/2$. 

For $w\in S_n$, its \emph{Lehmer code} is $c(w) = (c_1, \ldots, c_n)$ with $c_i(w)=\#\{j>i:w(j)<w(i)\}$ for $i=1, \ldots, n$. Then the inversion number $\ell(w)=\sum_i c_i(w)$ and in fact the map $c:S_n\to C_n$ which sends $w$ to $c(w)$ is a bijection. 

\begin{proposition}\label{s9:triangular}
Every Schubert polynomial $\Sc_w$ with $w\in S_n$ belongs to $V_n$ and it can be written as 
\begin{equation}\label{s9:code-leading}
 \Sc_w=\p{x}^{c(w)}+
 \sum_{\substack{\p{\alpha}\in C_n,\ |\p{\alpha}|=\ell(w)\\
                       \p{x}^{\p{\alpha}} \prec \p{x}^{c(w)}}} k_{\p{\alpha},w} \p{x}^{\p{\alpha}},
 \qquad k_{\p{\alpha},w}\in\Z.
\end{equation}
Consequently the Schubert polynomials $\{\Sc_w: w \in S_n\}$ form an integer basis of $V_n$.
\end{proposition}

\begin{proof}
By~\cite[Lemma~3.1]{HamakerPechenikSpeyerWeigandt2020}
(see also~\cite[Theorem~3.7 and Corollary~3.9]{BergeronBilley1993}), we know that $\Sc_w\in V_n$ for each $w\in S_n$, and its
leading term in any monomial order satisfying $x_n > \cdots > x_1$ is $\p{x}^{c(w)}$ with coefficient $1$. In particular, this holds for the graded
reverse lexicographic order fixed above. Since $\Sc_w$
is homogeneous of degree $\ell(w)$, we obtain
\eqref{s9:code-leading}.

Since the Lehmer code gives a bijection between $S_n$ and
$C_n$, the change-of-basis matrix between the Schubert
polynomials and the standard monomials, ordered increasingly
by their leading monomials, is an integer unit upper
triangular matrix. Hence it is invertible over $\Z$,
which proves the last assertion.
\end{proof}

We know that Schubert polynomials form an integer basis of $A_n$, and thus any $F\in P_n$ has unique integer coordinates $d_w(F)$ such that
\begin{equation*}%
 \bar F=\sum_{w\in S_n}d_w(F)\bar\Sc_w.
\end{equation*}
For a product $F=\Sc_u\Sc_v$ these coordinates are the Schubert structure constants $c_{u,v}^w$.

Start with $P=F$, $\mathbf B=0\in P_n^n$, and an empty record of Schubert reductions. For any nonzero current polynomial $P\in P_n$, let $t=\LM(P)$ and $b=\LC(P)\in\Z\setminus\{0\}$. Next we will reduce $P$ repeatedly w.r.t. its current leading monomial $t$ in the following two cases.

\paragraph{Gr\"{o}bner reduction.}
If $t$ is a nonstandard monomial, we use the traditional reduction with leading monomials of $\p{g}^{(n)}$. Let $i=\min\{j:x_j^{n-j+1}\mid t\}$ and $q=b\,t/x_i^{n-i+1}$, and replace
\begin{equation*}%
 P\longleftarrow P-qg_i^{(n)},\qquad B_i\longleftarrow B_i+q.
\end{equation*}
Note that the multiplier $q$ is a signed integer monomial. %
A negative leading coefficient requires subtracting a negative multiple.

\paragraph{Schubert reduction.}
If $t=\p{x}^{\p{\alpha}}$ is standard, find the unique $w\in S_n$ whose Lehmer code is $\p{\alpha}$, and replace
\begin{equation*}%
 P\longleftarrow P-b\Sc_w.
\end{equation*}
If $b>0$, this reduction removes $b$ copies of the entire polynomial $\Sc_w$. In general the subtraction is signed, and we record this reduction as $(w, b)$, and the integer $b$ is called the \emph{coefficient} of Schubert reduction. 

Since the current leading monomial is either standard or not, the polynomial to reduce it is uniquely determined in both cases. This kind of reduction is well-defined, and we call it a \emph{mixed reduction} with Schubert polynomials and Gr\"{o}bner basis. For a general input polynomial, the coefficient $b$ of Schubert reduction can be negative. We first prove the termination of this mixed reduction for any polynomial in $P_n$. 

\begin{proposition}\label{s9:extraction}
For every $F\in P_n$, mixed reduction terminates at zero, and each
$w\in S_n$ occurs in at most one Schubert reduction. If all the Schubert reductions are recorded as $(w_1,b_1),\ldots,(w_s,b_s)$, then
\begin{equation*}%
 F=\sum_{k=1}^s b_k\Sc_{w_k}+\Avec\cdot\gbvec^{(n)} \mbox{   and }b_k=d_{w_k}(F),
\end{equation*}
with $\Avec \in P_n^n$.
\end{proposition}

\begin{proof}
We first prove the termination of the mixed reduction. Let $P$ be the current polynomial in the reduction. If $P\ne0$, then its leading monomial is either standard or nonstandard, and a corresponding reduction is always available. Since both the Gr\"obner basis generators and the Schubert polynomials are monic, each reduction cancels the leading term of $P$ and introduces only monomials strictly smaller than $\ini(P)$. Thus the leading monomial strictly decreases after each reduction whenever the resulting polynomial is nonzero. Moreover, neither kind of reduction increases the degree. Since there are only finitely many monomials of degree at most $\deg F$ for $F\ne0$, the mixed reduction terminates at zero.

Suppose that at some stage of the mixed reduction, the Schubert reductions recorded so far are $(w_1,b_1),\ldots,(w_j,b_j)$ and the current ideal vector is $\mathbf B$. Then we have the following equality
\begin{equation}\label{s9:output-invariant}
    F=P+\sum_{k=1}^j b_k\Sc_{w_k}
        +\mathbf B\cdot\gbvec^{(n)}.
\end{equation}
With the leading monomial of $P$ strictly decreasing in the
whole reduction process, each monomial can appear as the
leading monomial at most once. By
Proposition~\ref{s9:triangular}, the Schubert polynomials
have distinct leading monomials, and thus each $w\in S_n$
occurs in at most one Schubert reduction.

When the mixed reduction terminates, we have $P=0$ and $j=s$. Passing~\eqref{s9:output-invariant} to the quotient ring $A_n$, we obtain $\overline F=\sum_{k=1}^s b_k\overline{\Sc_{w_k}}$. Since the Schubert classes form an integer basis of $A_n$,
we have $b_k=d_{w_k}(F)$ for each $k=1,\ldots,s$, and
$d_w(F)=0$ for every unrecorded permutation $w$.
\end{proof}

For a polynomial $F \in P_n$, suppose now that $d_w(F)\ge0$ for every $w\in S_n$. This assumption
gives the standard representative
\begin{equation*}%
 Q=\sum_w d_w(F)\Sc_w\in V_n,\qquad F-Q\in I_n.
\end{equation*}

\begin{corollary}\label{s9:positive-batches}
Let $F\in P_n$ be a polynomial such that $d_w(F)\geq0$ for
every $w\in S_n$. Then every Schubert reduction in the mixed
reduction of $F$ has a positive coefficient. Moreover, for
each $w\in S_n$ with $d_w(F)>0$, the Schubert polynomial
$\Sc_w$ is used exactly once, with coefficient $d_w(F)$.
When $d_w(F)=0$, no Schubert reduction w.r.t. $\Sc_w$ occurs.
\end{corollary}

\begin{proof}
By Proposition~\ref{s9:extraction}, every Schubert reduction
w.r.t. $\Sc_w$ has coefficient $d_w(F)$. Since this
coefficient is nonzero by the definition of Schubert
reduction and $d_w(F)\geq0$ by assumption, it must be positive.
Moreover, each permutation occurs in at most one Schubert
reduction, and every unrecorded permutation has zero
Schubert coordinate. The conclusions follow immediately.
\end{proof}

\begin{corollary}\label{s9:ssc}
Let $u,v$ be two permutations in $S_n$ and assume that $c_{u,v}^w\ge0$ for all $w\in S_n$.
Apply the mixed reduction to the product $\Sc_u\Sc_v$. Then for every $w$, its coefficient of Schubert reduction equals $c_{u,v}^w$, and it is zero if the corresponding Schubert reduction is absent.
\end{corollary}

\begin{proof}
By the definition of the structure constants, we have $d_w(\Sc_u\Sc_v)=c_{u,v}^w$, and the conclusion follows from Proposition~\ref{s9:extraction} and Corollary~\ref{s9:positive-batches}. A batch of coefficient $b>0$ consists of $b$ unit Schubert reductions, since each unit subtraction decreases the leading coefficient by one and introduces no larger monomial.
\end{proof}

For the products of Schubert and two-row Schur polynomials studied in this paper, the required nonnegativity follows directly from the positive certificates constructed above.

\subsection{An illustrative example}
Consider the product $F=\Sc_{12435}s_{(2,2)}(\p{x}_3)$ of the following two polynomials:
\begin{equation*}
\Sc_{12435} =x_1+x_2+x_3, \quad s_{(2,2)}(\p{x}_3) = x_1^2x_2^2+x_1^2x_2x_3+x_1^2x_3^2
       +x_1x_2^2x_3+x_1x_2x_3^2+x_2^2x_3^2.
\end{equation*}
With $\Sc_{24513}=x_1x_2^2x_3^2+x_1^2x_2x_3^2+x_1^2x_2^2x_3$, we have $ F=\Sc_{24513}-h_1(\p{x}_3)g_2^{(5)}+h_2(\p{x}_2)g_3^{(5)}$. The steps in the mixed reduction of $F$ are recorded in the following table. 

\begin{center}
\begin{tabular}{@{}clll@{}}
Step& Leading term &Reduction type&Polynomial actually subtracted\\
1&$x_2^2x_3^3$&Gr\"{o}bner&$x_2^2g_3^{(5)}$\\
2&$-x_2^4x_3$&Gr\"{o}bner&$-x_3g_2^{(5)}$\\
3&$-x_2^5$&Gr\"{o}bner&$-x_2g_2^{(5)}$\\
4&$x_1x_2x_3^3$&Gr\"{o}bner&$x_1x_2g_3^{(5)}$\\
5&$x_1x_2^2x_3^2$&Schubert&$\Sc_{24513}$\\
6&$-x_1x_2^4$&Gr\"{o}bner&$-x_1g_2^{(5)}$\\
7&$x_1^2x_3^3$&Gr\"{o}bner&$x_1^2g_3^{(5)}$\\
\end{tabular}
\end{center}

At step 5 the Lehmer code of $x_1x_2^2x_3^2$ is $(1,2,2,0,0)$ and it corresponds to the permutation $24513$. The
current leading coefficient is 1, so this Schubert reduction is recorded as $(24513,1)$. Just before that step, the complete polynomial is
\begin{equation*}
 F_4=x_1x_2^2x_3^2-x_1x_2^4+x_1^2x_3^3
       +2x_1^2x_2x_3^2+2x_1^2x_2^2x_3+x_1^3x_3^2+x_1^3x_2x_3+x_1^4x_3,
\end{equation*}
and subtracting the whole $\Sc_{24513}$ leaves
\begin{equation*}
 F_5=-x_1x_2^4+x_1^2x_3^3+x_1^2x_2x_3^2+x_1^2x_2^2x_3 +x_1^3x_3^2+x_1^3x_2x_3+x_1^4x_3.
\end{equation*}
Then steps 6 and 7 will reduce it to $0$, and the final vector is $\mathbf B=(0,-h_1(\p{x}_3),h_2(\p{x}_2),0,0)$. There are six Gr\"{o}bner reductions and one Schubert reduction, and $c_{12435,14523}^{24513}=1$. 

\bibliographystyle{amsplain}
\bibliography{references}

\end{document}